\documentclass[11pt]{article}
\usepackage[affil-it]{authblk}
\usepackage[utf8]{inputenc}
\usepackage[T1]{fontenc}
\usepackage{amsmath,amssymb,amsthm,mathrsfs}
\usepackage{multirow}
\usepackage{multicol}
\usepackage{algorithm}
\usepackage{algpseudocode}
\usepackage{geometry}
\usepackage{graphicx}
\usepackage{hyperref}
\usepackage{natbib}
\usepackage{booktabs}
\newtheorem{proposition}{Proposition}

\title{Zone-wise Free-Form Deformation and Orthogonal Autoencoders for \\
Local Reduced-Order Modelling of Multi-Zone Parametrised Geometries: \\
A Kernel Ridge Regression Comparison}

\author[1]{Guglielmo Padula\footnote{guglielmo.padula@sissa.it}}
\author[1]{Gianluigi Rozza\footnote{gianluigi.rozza@sissa.it}}

\affil[1]{SISSA, Via Bonomea 265, 34136 Trieste, Italy}

\begin{document}

\maketitle

\begin{abstract}
Reduced order models (ROMs) for parametrised PDEs typically employ a single global map from a low-dimensional latent space to the high-fidelity solution. For systems with multiple well-separated geometric subdomains, a global basis may not capture zone-specific variability, which can force larger latent dimensions to represent weakly coupled regions.

We propose a zone-decomposed generative reduction framework for meshes which are split into zones. Each zone is deformed independently using its own FFD map and an exact volume-preserving correction. We then compress the zone geometries using a dedicated symmetric orthogonal autoencoder (with a slightly modified Eckart-Young-Schmidt initialisation) to yield local, low-dimensional latent variables per zone. We run full-order simulations on sampled zone-wise geometries to obtain the quantities of interest (QoIs), then use Kernel Ridge Regression (KRR) to learn the map from the local coordinates to the QoI.

Although the individual elements are largely established, the real innovation lies in how they're combined. Compared with a global baseline that uses a single regressor on concatenated zone coordinates, our local representation yields a KRR QoI surrogate with lower leave-one-out error. This demonstrates that zone-level deformation and reduction can indeed improve the non-intrusive ROMs for multi-component parametrised geometries.\end{abstract}
\section{Introduction}
Developing reduced-order models for shape-parameterised PDEs is a difficult problem in computational science and engineering, with applications in aerodynamic shape optimisation, structural design, and biomedicine. Standard approaches include projection-based methods such as the Reduced Basis method or Proper Orthogonal Decomposition (POD) \cite{quarteroni_reduced_2016, benner_survey_2015}. These methods use a Galerkin projection onto a low-dimensional linear subspace, whose basis is formed from a small number of basis functions derived from high-fidelity snapshots. In contrast, parameter-space reduction approaches such as Active Subspaces \cite{constantine_active_2015} seek to identify a low-dimensional structure in the parameter space rather than the solution manifold. These linear methods are effective when the Kolmogorov $n$-width of the solution manifold decays rapidly, but they often do not suit problems with a highly nonlinear or multi-regime solution or shape manifold. This has led to a search for nonlinear and data driven approaches, for example deep learning based ROMs which use autoencoders to learn nonlinear trial manifolds and reduced dynamics from data without any explicit use of the full order operators \cite{fresca_comprehensive_2021, fresca_pod-dl-rom_2022, lee_model_2020, conti_reduced_2023, franco_deep_2026}; operator inference methods which learn structured reduced operators in a non-intrusive manner from simulation data \cite{peherstorfer_data-driven_2016, mcquarrie_nonintrusive_2023, geelen_operator_2023, kramer_learning_2024}; neural operator and physics informed surrogate models which learn to approximate the solution operator for parametrised PDEs in a mesh and discretisation independent manner \cite{li_fourier_2020, lu_learning_2021, raissi_physics-informed_2019}; and generative approaches based on GANs, variational autoencoders, normalising flows or diffusion models which learn the probability distribution of the parameterised solutions or geometries \cite{goodfellow_generative_2014, kingma_auto-encoding_2013, ho_denoising_2020, coscia_generative_2024, guo_normalizing_2022}.

Another line of research is closely related but distinct, focusing on the geometric aspects of parametrised problems, especially creating concise, manageable representations of allowable shape variations and finding effective ways to sample them. Free-Form Deformation (FFD)—a method developed for deforming solid geometric models by placing them within a lattice of control points and using trivariate Bernstein polynomial mappings, which can be applied either globally or locally and to any surface primitive \cite{sederberg_free-form_1986}—has since become a standard component in shape-optimisation and mesh-morphing procedures in fields such as computational fluid dynamics, structural mechanics, and biomedical engineering \cite{salmoiraghi_free-form_2018, chapelier_free-form_2021, fukuda_efficient_2024}. In this regard, FFD is often combined with mesh morphing and reduced-order modelling to enable efficient aerodynamic shape design. Moreover, FFD has been successfully linked with generative models to produce compact parametrisations of shape variability that are still probabilistically consistent \cite{padula_generative_2024, padula_generative_2025}. For example, a generative model for admissible deformations under linear geometric constraints reduces the parameter-space dimension and lowers the order of the associated reduced model. More recently, researchers have introduced temporally varying trajectories of FFD control points into flow-based generative architectures to describe dynamic mesh motions with formal expressivity guarantees \cite{padula_generative_2026}. Here, the deformation is formulated as the solution flow of an ODE driven by a time-dependent FFD field and coupled with a flow-based generative model that provides a compact latent parametrisation.

A major drawback in both model reduction and generative deformation is the assumption that one global, low-dimensional representation is enough to describe the entire computational domain. This assumption breaks down when the geometry includes several weakly connected regions—such as separate parts in an assembly, areas with nonuniform material behaviour or deformation responses, or subdomains controlled by different design variables or operating conditions. In such cases, relying on a single global basis or a common generative latent space forces the model to account for variations across all regions simultaneously, which in turn pushes the required latent dimension well beyond what would be needed to describe each region individually. As a result, both compression quality and the data efficiency of subsequent regression models degrade. In shape parameterisation, this situation is analogous to a well-known issue in model-order reduction: when the solution manifold displays distinctly different regimes in parameter or state space, locally constructed reduced bases outperform global methods. Specifically, building local reduced-order bases by splitting the solution space into subsets and assigning each subset an (approximately) optimal basis greatly improves both accuracy and computational efficiency for problems with moving fronts, discontinuities, or sharp regime changes caused by parameters \cite{amsallem_nonlinear_2012, zhan_local_2015}. This approach has since been further developed using projection-based techniques that generate compact and well-separated local subspaces \cite{amsallem_pebl-rom_2016}, and has also been extended to allow online interpolation among locally trained reduced models over an appropriate manifold of reduced operators \cite{amsallem_nonlinear_2012,amsallem_interpolation_2008, amsallem_method_2009, amsallem_online_2011, ruan_structured_2026}. Localisation strategies similar to this have also been investigated in non-intrusive settings, for example by combining spatial decomposition with operator inference \cite{geelen_localized_2022}, or by fusing several non-intrusive ROMs—those developed using different reduction and regression methods—using spatially varying weights that give priority to the model performing best in each region \cite{ivagnes_enhancing_2025}.

Building on these two areas of research, we suggest extending the localisation principle to the geometric deformation and reduction pipeline itself, rather than applying it only at the reduced-dynamics stage or during regression. The final stage of this pipeline constructs a surrogate mapping from the reduced coordinates to the local QoIs using Kernel Ridge Regression (KRR), a natural choice since it has long been used in reduced-order and surrogate modelling and offers accurate point predictions \cite{padula_brief_2024}. Benchmark studies on reduced-order modelling show it performs competitively with neural-network- and radial-basis-function-based surrogates \cite{ivagnes_enhancing_2025}. Moreover, it enables efficient, reliable estimation of the generalisation error via leave-one-out cross-validation \cite{bousquet_stability_2002}. Lastly, reduced dynamics based on KRR have recently shown good predictive accuracy when combined with quadratic and other nonlinear reduction methods for forecasting complex dynamical systems, while maintaining rigorous uncertainty quantification \cite{padula_quadratic_2026}.

Our main contribution is a {zone-wise geometric deformation and reduction pipeline} that applies the localisation approach to the parametrisation and compression stages as well, rather than restricting it to the reduced dynamics or regression stages. Specifically, the pipeline:
\begin{itemize}
\item splits the mesh into multiple regions and assigns each one its own {independent FFD control lattice}, so that deformation within any particular region is parameterised without being unnecessarily linked to deformations in the other regions;
\item encodes the deformed geometry of each zone using a dedicated {symmetric orthogonal autoencoder} (SOAE) of \cite{brivio_deep_2025}, initialised with a modified version of its Eckart–Young–Schmidt (EYS) procedure in which all biases beyond the first layer are set to zero, so that each zone-wise latent space becomes a well-controlled nonlinear counterpart of a local POD basis, rather than an unconstrained black-box representation;
\item derives, from these zone-dependent latent spaces, a set of {local} low-dimensional generative coordinates that can be sampled to create new feasible multi-zone geometries, after which full-order simulations are carried out on them to assess the QoIs;
\item It provides these local coordinates to the local KRR surrogates so we can assess how the local geometric reduction step affects the accuracy of the subsequent regression.
\end{itemize}
All of the individual components (FFD, the volume correction as given in \cite{padula_generative_2024}, the SOAE as described in \cite{brivio_deep_2025}, KRR) have been taken from existing literature, the only modification being the zero-bias adjustment to the initialisation of the EYS (Section~\ref{sec:oae}); the novelty of this study is the way in which these components are combined on a zone-by-zone basis. Since similar improvements have been seen in the case of localised reduced bases and localised operator inference, we want to examine whether the local zone-wise coordinates can separate independent sources of geometric variability, thus providing a lower-dimensional and more regular input space for the regression task and, as a result, improving the predictive performance of KRR when compared to a global-reduction baseline.

The rest of this paper is arranged as follows: first, we give the zone-wise FFD parametrisation (Section \ref{sec:ffd}) and describe the development of an orthogonal autoencoder–based local reduced generative model for each zone (Section \ref{sec:oae}). Next, we bound the distance between the sampled and decoded shape distributions (Section \ref{sec:kl}). We then compare the proposed local reduced coordinates with a global baseline using Kernel Ridge Regression (Section~\ref{sec:krr}), including the accuracy improvements achieved by the zone-decomposed approach on two parametrised multi-zone test cases (Section \ref{sec:results}).

\section{Methodology}
\begin{figure}[tb]
\centering
\includegraphics[width=\textwidth]{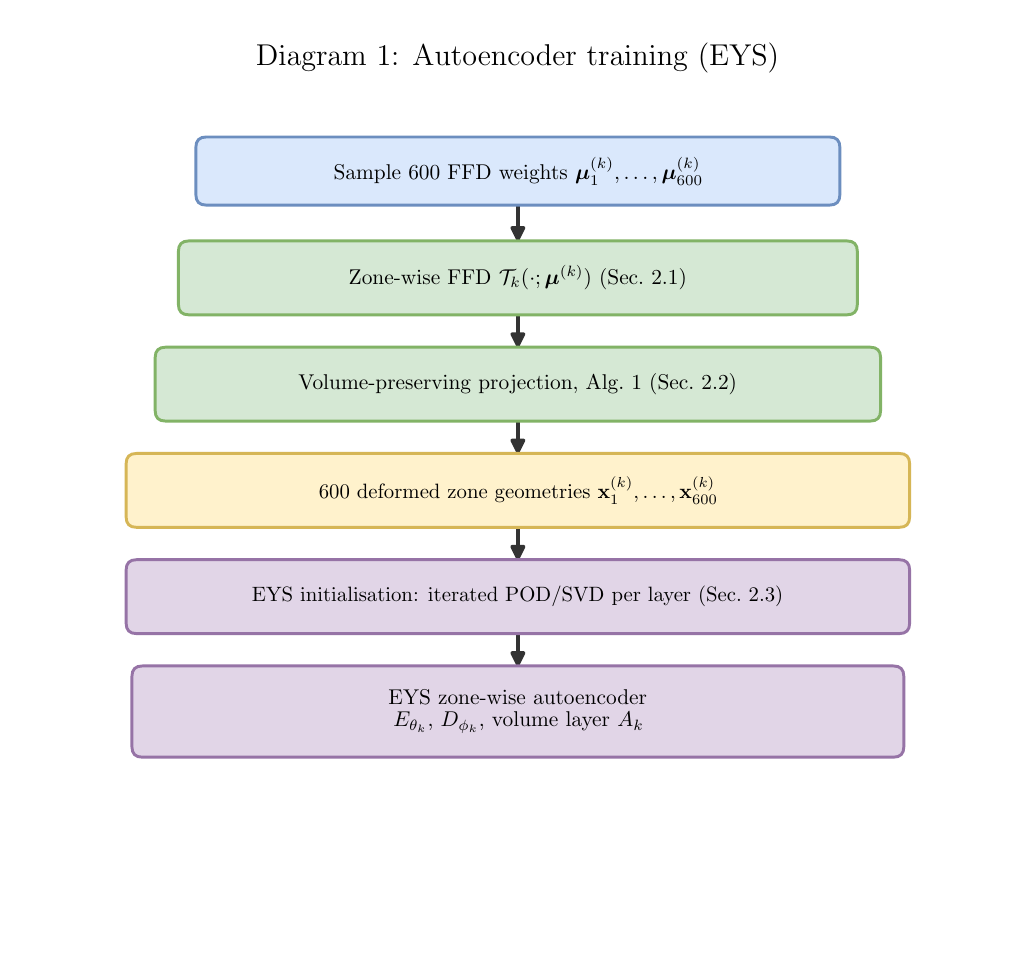}
\caption{The procedure for training the zone-wise orthogonal autoencoder involves generating a first batch of $600$ FFD samples per zone (as described in Sections~\ref{sec:ffd}--\ref{sec:volume}) and using these exclusively to establish the modified EYS initialisation mentioned in Section~\ref{sec:oae}; at this stage, no full-order simulation is carried out, and no further gradient-based training is performed.}
\label{fig:pipeline_train}
\end{figure}

\begin{figure}[tb]
\centering
\includegraphics[width=\textwidth]{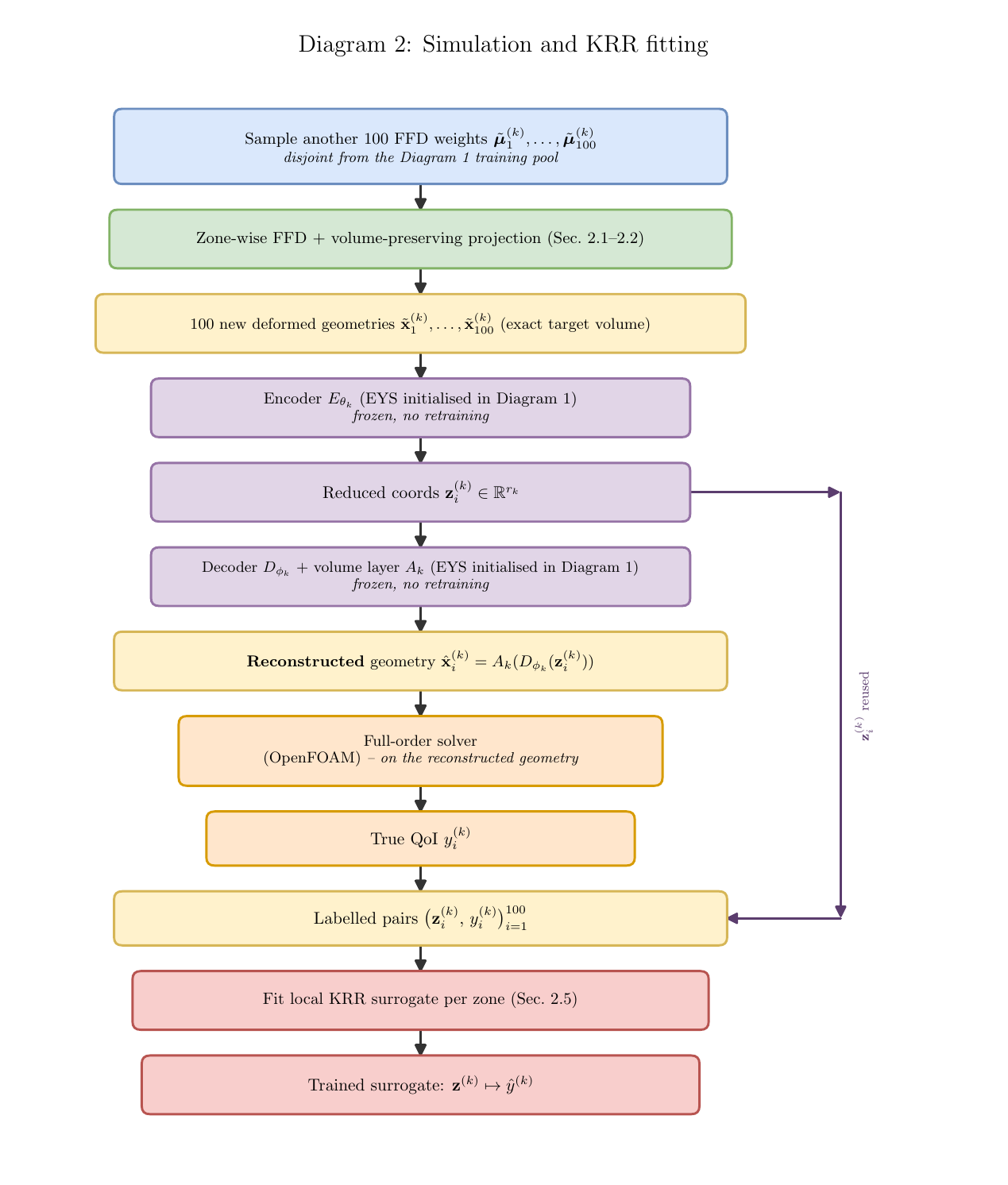}
\caption{The procedure used to obtain the local ROM surrogate is as follows: a second, independent batch of 100 FFD samples per zone is produced, then encoded by the encoder that was trained in Fig.~\ref{fig:pipeline_train} (this encoder remaining unchanged and not retrained) into reduced coordinates $\mathbf{z}_i^{(k)}$, after which it is decoded back via the trained decoder and the volume layer $A_k$. The geometry $\hat{\mathbf{x}}_i^{(k)}$, and not the original FFD sample, is passed on to the (expensive) full-order solver to compute the true QoI $y_i^{(k)}$, thus ensuring that the resulting label exactly corresponds to the geometry represented by $\mathbf{z}_i^{(k)}$. The 100 labelled pairs $(\mathbf{z}_i^{(k)}, y_i^{(k)})$ per zone are then used to fit the local KRR surrogate described in Section~\ref{sec:krr}.}
\label{fig:pipeline_apply}
\end{figure}

Let the domain $\Omega \subset \mathbb{R}^3$ be discretised by means of a mesh whose nodal coordinates are $\mathbf{x}^0 \in \mathbb{R}^{n}$ in the reference (undeformed) configuration, the number $n$ being the total number of degrees of freedom. We suppose that $\Omega = \bigcup_{k=1}^{K} \Omega_k$ is divided into $K$ non-overlapping subzones. We denote by $\mathbf{x}^{0,(k)} \in \mathbb{R}^{n_k}$ the portion of the reference mesh coordinates associated with the zone $\Omega_k$, such that $n = \sum_{k=1}^{K} n_k$. Figure~\ref{fig:pipeline_train} illustrates the autoencoder initialisation, and Figure~\ref{fig:pipeline_apply} describes the ROM pipeline. The remainder of this section details the individual stages of the proposed pipeline.

\subsection{Zone-wise Free-Form Deformation}
\label{sec:ffd}

For each subdomain $\Omega_k$, we construct a separate Free-Form Deformation (FFD) mapping. Near the bounding box of $\Omega_k$ we create a lattice with $(L_k+1)(M_k+1)(N_k+1)$ control points. Let $\mathbf{x}_0^{(k)} \in \mathbb{R}^3$ denote the origin of the lattice and let $\Psi_k = [\mathbf{e}_1^{(k)} \mid \mathbf{e}_2^{(k)} \mid \mathbf{e}_3^{(k)}] \in \mathbb{R}^{3\times 3}$ be the matrix whose columns are the (possibly non-orthogonal) lattice edge vectors. The point $\mathbf{x} \in \Omega_k$ is first converted into parametric coordinates $(s,t,u) \in [0,1]^3$ via the affine relationship
\begin{equation}
(s,t,u)^{\!\top} = \Psi_k^{-1}\bigl(\mathbf{x} - \mathbf{x}_0^{(k)}\bigr).
\end{equation}
The undeformed control points of the lattice are denoted by $\mathbf{P}^{0,(k)}_{lmn} \in \mathbb{R}^3$, with $l=0,\dots,L_k$, $m=0,\dots,M_k$, $n=0,\dots,N_k$, and are shifted by zone-dependent deformation vectors $\boldsymbol{\mu}^{(k)}_{lmn} \in \mathbb{R}^3$,
\begin{equation}
\mathbf{P}^{(k)}_{lmn}\!\left(\boldsymbol{\mu}^{(k)}\right) = \mathbf{P}^{0,(k)}_{lmn} + \boldsymbol{\mu}^{(k)}_{lmn}.
\end{equation}
The free parameters associated with zone $k$ are expressed as $\boldsymbol{\mu}^{(k)} = \bigl(\boldsymbol{\mu}^{(k)}_{lmn}\bigr)_{l,m,n} \in \mathbb{R}^{3(L_k+1)(M_k+1)(N_k+1)}$, and the deformed point in parametric space is obtained using the trivariate Bernstein tensor-product representation
\begin{equation}
T_k(s,t,u;\boldsymbol{\mu}^{(k)}) = \sum_{l=0}^{L_k} \sum_{m=0}^{M_k} \sum_{n=0}^{N_k} b_{l,L_k}(s)\, b_{m,M_k}(t)\, b_{n,N_k}(u)\, \mathbf{P}^{(k)}_{lmn}\!\left(\boldsymbol{\mu}^{(k)}\right).
\end{equation}
The Bernstein basis functions are given by the expression $b_{l,L}(s) = \binom{L}{l} s^l (1-s)^{L-l}$. The deformed point in physical space is then obtained as
\begin{equation}
\mathcal{T}_k(\mathbf{x};\boldsymbol{\mu}^{(k)}) = \mathbf{x}_0^{(k)} + \Psi_k\, T_k\!\left(\Psi_k^{-1}\bigl(\mathbf{x}-\mathbf{x}_0^{(k)}\bigr);\boldsymbol{\mu}^{(k)}\right).
\end{equation}
The overall mesh deformation is constructed by applying $\mathcal{T}_k$ independently in each zone, namely:
\begin{equation}
\mathcal{T}(\mathbf{x};\boldsymbol{\mu}) = \mathcal{T}_k(\mathbf{x};\boldsymbol{\mu}^{(k)}) \quad \text{if } \mathbf{x}\in\Omega_k, \qquad \boldsymbol{\mu} = \bigl(\boldsymbol{\mu}^{(1)},\dots,\boldsymbol{\mu}^{(K)}\bigr).
\end{equation}
Control points on the interfaces $\partial\Omega_k \cap \partial\Omega_j$ are shared by neighbouring zones and held fixed with respect to both $\mathcal{T}_k$ and $\mathcal{T}_j$. This ensures $ C^0$ continuity of the deformed mesh at the interfaces between the zones. If the transformation $\mathcal{T}(\cdot;\boldsymbol{\mu})$ is computed on the reference mesh $\mathbf{x}^0$ for a given parameter vector $\boldsymbol{\mu}$, the outcome is a deformed mesh $\mathbf{x} = \mathcal{T}(\mathbf{x}^0;\boldsymbol{\mu})$, and the portion of this deformed mesh which lies in zone $k$ is denoted by $\mathbf{x}^{(k)} \in \mathbb{R}^{n_k}$.

\subsection{Volume-Preserving Correction for Zone-wise FFD on Polyhedral Meshes}
\label{sec:volume}

Normally, an unconstrained FFD map does not preserve the volume enclosed by a zone's boundary surface, even though several of the physical situations we aim to model---such as rigid inclusions, immersed obstacles, or sub-domains that have been removed from a background mesh---are only physically meaningful if this volume remains constant. For this reason, we extend the zone-wise FFD introduced in Section~\ref{sec:ffd} by adding an exact, closed-form volume-correction step. Rather than employing a general approach based on triangulated meshes, we work directly with the native polyhedral representation used by the finite-volume software OpenFOAM~\cite{jasak_error_1996, jasak_openfoam_2009}. In this representation, a zone boundary is stored as a set of coherently oriented polygonal faces (for example, following a right-hand-rule winding) with an arbitrary number of vertices, with no assumption or requirement concerning the triangulation of the faces or of the volume they enclose.

\paragraph{A discrete divergence theorem in $\mathbb{R}^k$.} In this subsection we consider a single zone and drop the zone index, so that $k$ denotes only the spatial dimension. Let $\Omega$ be a bounded polytope in $\mathbb{R}^k$ whose boundary $\partial\Omega$ is a coherently outward-oriented union of $(k{-}1)$-dimensional facets $f$. Since the divergence of the position field $\mathbf{x}\in\mathbb{R}^k$ is equal to $k$, the divergence theorem gives
\begin{equation}
V_k(\Omega) = \frac{1}{k}\oint_{\partial\Omega} \mathbf{x}\cdot\mathbf{n}\,dA = \frac{1}{k}\sum_{f\subset\partial\Omega} \mathbf{S}_f\cdot\mathbf{x}_f,
\label{eq:vol_general}
\end{equation}
where $\mathbf{S}_f\in\mathbb{R}^k$ is the outward area vector of facet $f$ and $\mathbf{x}_f$ is a point on $f$. If the facet is planar, the value of $\mathbf{S}_f\cdot\mathbf{x}_f$ is the same for all points of the facet; if it is non-planar, this is no longer true, and $\mathbf{x}_f$ is taken to be the vertex centroid, as specified below. This formula is used in two cases in the present study, and neither requires an explicit triangulation of the faces or cells:
\begin{itemize}
\item \textbf{$k=2$ (planar zones obtained by uniform extrusion):} the boundary $\partial\Omega$ is a closed polygon with vertices $\mathbf{p}_i=(x_i,y_i)$, $i=1,\dots,m$, arranged in counterclockwise order, with $\mathbf{p}_{m+1}:=\mathbf{p}_1$. Each edge $f_i=(\mathbf{p}_i,\mathbf{p}_{i+1})$ has an outward area (length) vector $\mathbf{S}_i=(y_{i+1}-y_i,\,-(x_{i+1}-x_i))$, that is, the edge vector rotated clockwise by $90^\circ$, and a midpoint $\mathbf{x}_i=\tfrac12(\mathbf{p}_i+\mathbf{p}_{i+1})$; substituting these expressions into \eqref{eq:vol_general} with $k=2$ yields the shoelace formula
\begin{equation}
A(\Omega) = \frac{1}{2}\sum_{i=1}^{m} \left(x_i y_{i+1} - x_{i+1} y_i\right).
\label{eq:area2d}
\end{equation}
\item \textbf{$k=3$ (general polyhedral zones, arbitrary OpenFOAM faces):} each boundary face $f$ is a coherently ordered vertex loop $\mathbf{p}_1^f,\dots,\mathbf{p}_{m_f}^f\in\mathbb{R}^3$, which may be non-planar and non-triangular. Taking the vertex centroid $\mathbf{x}_f = \tfrac{1}{m_f}\sum_{i=1}^{m_f}\mathbf{p}_i^f$ as the fan point---the same decomposition OpenFOAM itself employs when computing the area vectors of arbitrary polygons---the face area vector is
\begin{equation}
\mathbf{S}_f = \frac{1}{2}\sum_{i=1}^{m_f} \left(\mathbf{p}_i^f - \mathbf{x}_f\right)\times\left(\mathbf{p}_{i+1}^f - \mathbf{x}_f\right), \qquad \mathbf{p}_{m_f+1}^f := \mathbf{p}_1^f,
\end{equation}
and \eqref{eq:vol_general} with $k=3$ gives
\begin{equation}
V(\Omega) = \frac{1}{3}\sum_{f\subset\partial\Omega} \mathbf{S}_f\cdot\mathbf{x}_f,
\label{eq:vol3d}
\end{equation}
which is exact for the boundary surface obtained by fanning each face from its vertex centroid.
\end{itemize}

\subsubsection{Discrete volume, its gradient, and application to FFD}
Let the boundary points of the zone be $\mathbf{P}=(\mathbf{p}_i)_i$, where $\mathbf{p}_i=(x_i^{(1)},\dots,x_i^{(k)})$, and collect the $d$-th coordinates in the array $\mathbf{x}^{(d)}$. Since $\mathbf{x}_f$ is linear in the vertex coordinates, \eqref{eq:area2d} and \eqref{eq:vol3d} are multilinear in $\mathbf{x}^{(1)},\dots,\mathbf{x}^{(k)}$: if all the other directions are held fixed, they are exactly linear in $\mathbf{x}^{(d)}$, so that
\begin{equation}
V_k(\mathbf{P}) = M_d\big(\mathbf{x}^{(1)},\dots,\widehat{\mathbf{x}^{(d)}},\dots,\mathbf{x}^{(k)}\big)\cdot \mathbf{x}^{(d)}, \qquad d=1,\dots,k,
\label{eq:vol}
\end{equation}
where the hat denotes omission and $M_d = \partial V_k/\partial\mathbf{x}^{(d)}$ is assembled facet by facet. Only the interior FFD control points are free, while the outer shell of the lattice is held at zero displacement in all the cases discussed in Section~\ref{sec:results}. For an axis-aligned lattice ($\Psi$ diagonal, as in all of our test cases), the boundary coordinates depend linearly and separately on the free weights of each direction, namely $\mathbf{x}^{(d)} = \mathbf{x}^{(d),0} + B\,\mathbf{w}_d$, where $B$ is a constant Bernstein design matrix and $\mathbf{w}_d$ collects the free weights in direction $d$. Substituting this into \eqref{eq:vol} gives
\begin{equation}
V_k = M_d\cdot\mathbf{x}^{(d),0} + \mathbf{c}_d\cdot\mathbf{w}_d, \qquad \mathbf{c}_d := B^{\top}M_d,
\label{eq:pullback}
\end{equation}
where $M_d$, and hence $\mathbf{c}_d$, depend on the weights of the other directions but not on $\mathbf{w}_d$.

\paragraph{Exact correction in one direction.} By \eqref{eq:pullback}, with all the other directions kept fixed, $V_k$ is an affine function of $\mathbf{w}_d$. The minimum-norm change of $\mathbf{w}_d$ that changes the volume by a prescribed amount $r$, that is, the minimiser of $\tfrac{1}{2}\|\Delta\mathbf{w}_d\|^2$ subject to $\mathbf{c}_d\cdot\Delta\mathbf{w}_d=r$, follows from the KKT conditions as
\begin{equation}
\Delta\mathbf{w}_d = \frac{r}{\|\mathbf{c}_d\|^2}\,\mathbf{c}_d,
\label{eq:softproj}
\end{equation}
and achieves the prescribed change exactly. In particular, setting $r=V_0-V_k$ restores the target volume in a single step, without Newton iterations, line searches, or convergence criteria.

\paragraph{Sweep over several directions.} When the correction is distributed across an ordered subset of $n\le k$ directions $d_1,\dots,d_n$, the $j$-th pass removes the fraction $1/(n-j+1)$ of the remaining defect, that is, $r_j=(V_0-V_k)/(n-j+1)$. Since each pass removes its share exactly, $V_k=V_0$ holds to machine precision after $n$ passes. Although each pass is a minimum-norm update in its own direction, the sweep as a whole is a greedy, direction-by-direction correction. It does not generally coincide with the minimum-norm projection onto the nonlinear constraint surface $\{V_k=V_0\}$. We summarise the procedure in Algorithm~\ref{alg:volproj}, adapted from~\cite{padula_generative_2024} to general coherently oriented polyhedral meshes. Because only a zone's free weights enter its constraint, we can correct all zones independently and in parallel.

\begin{figure}[t]
\centering
\includegraphics[width=\textwidth]{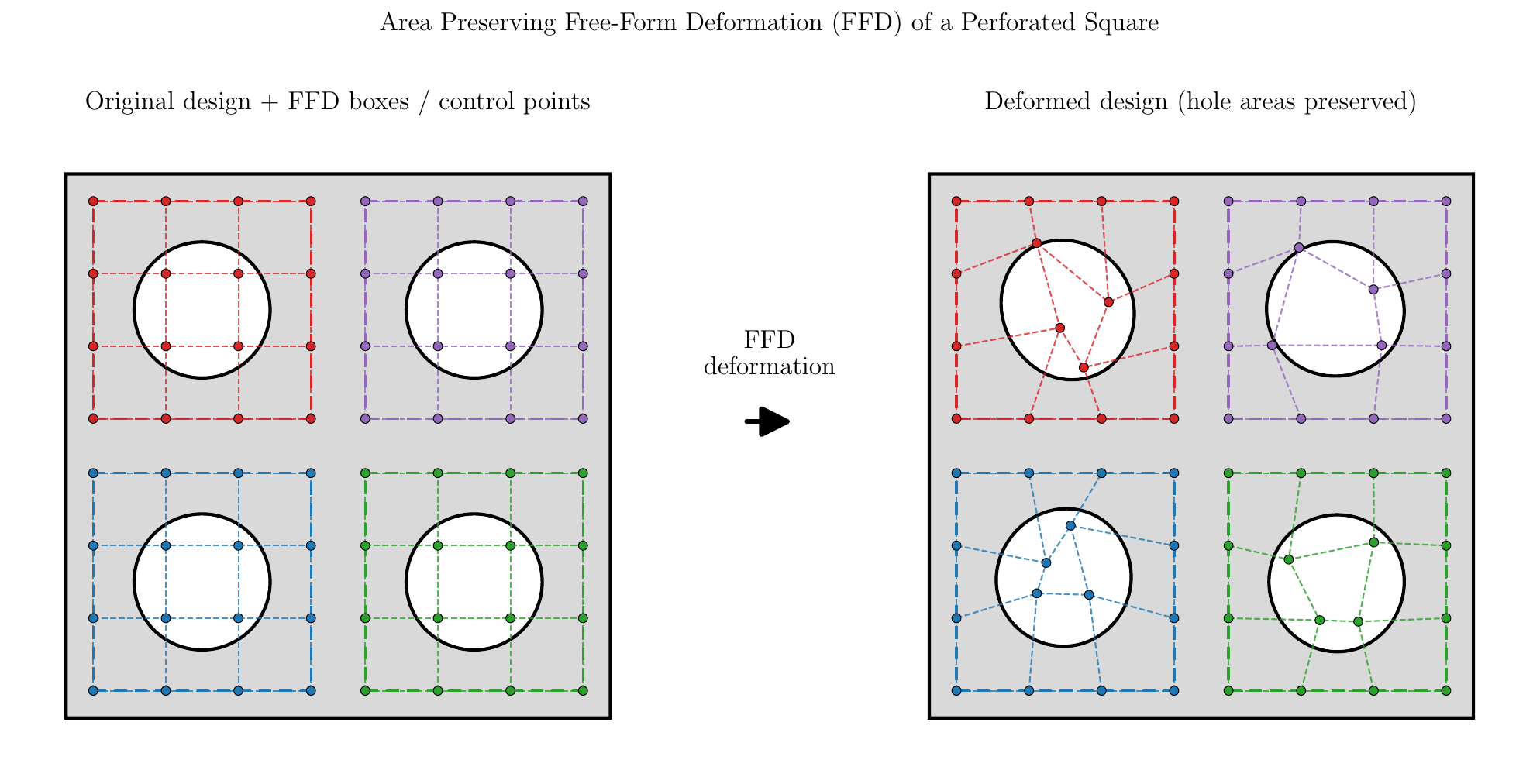}
\caption{Zone-wise, area-preserving FFD applied to a square domain containing four circular holes. Each hole has its own FFD zone (colour-coded), with a dedicated $4\times4$ Bernstein control lattice whose outer layer of control points is fixed at zero displacement, so that neighbouring zones remain geometrically decoupled (left: reference configuration). We obtain the deformed configuration (right) by modifying only the interior control points of each lattice. However, the lattices and hole boundaries are visibly distorted; we correct the area enclosed by each hole using the per-direction minimum-norm correction of Algorithm~\ref{alg:volproj} (the $k=2$, planar case of Eq.~\eqref{eq:area2d}) to match the reference area to machine precision.}
\label{fig:ffd}
\end{figure}

\paragraph{Correction of sampled and decoded geometries.} Algorithm~\ref{alg:volproj} is used in two situations. At sampling time, it is applied to each FFD weight vector before the deformation is evaluated, thus ensuring that every sampled geometry---whether it is used to construct the autoencoder, simulated directly, or held out---matches the reference volume of the undeformed discrete zone (or, for extruded $k=2$ zones, its cross-sectional area) to machine precision by construction; accordingly, the weight distribution of Section~\ref{sec:kl} is that of the corrected weights. When performing inference, the same procedure is carried out directly on the decoded boundary coordinates of each zone, using the update $\Delta\mathbf{x}^{(d)} = r\,M_d/\|M_d\|^2$ in place of \eqref{eq:softproj}, but only with respect to the boundary points which change across the training set (points that remain constant over all training snapshots, for example those on the fixed outer shell of the lattice, are retained at their reference positions); this specifies the decoder layer that is added to each zone's autoencoder (Section~\ref{sec:oae}). Fig.~\ref{fig:ffd} provides a graphical example.

\begin{algorithm}[t]
\caption{Per-direction minimum-norm volume correction of the free FFD weights of one zone}
\label{alg:volproj}
\begin{algorithmic}[1]
\Require free weights $\mathbf{w}_1,\dots,\mathbf{w}_k$; design matrix $B$; reference coordinates $\mathbf{x}^{(1),0},\dots,\mathbf{x}^{(k),0}$; coherently oriented boundary facets (no triangulation); target volume $V_0$; ordered directions $d_1,\dots,d_n$, $n\le k$
\Ensure corrected weights with $V_k=V_0$ to machine precision
\For{$j=1,\dots,n$}
    \State $d \gets d_j$
    \State $\mathbf{x}^{(i)} \gets \mathbf{x}^{(i),0}+B\mathbf{w}_i$ for $i=1,\dots,k$
    \State compute $V_k$ and $M_d$ facet by facet via Eq.~\eqref{eq:vol_general}
    \State $\mathbf{c}_d \gets B^{\top}M_d$
    \State $r \gets (V_0 - V_k)/(n-j+1)$
    \State $\mathbf{w}_d \gets \mathbf{w}_d + r\,\mathbf{c}_d/\|\mathbf{c}_d\|^2$
\EndFor
\State \Return $\mathbf{w}_1,\dots,\mathbf{w}_k$
\end{algorithmic}
\end{algorithm}
\subsection{Orthogonal Autoencoders for Local Reduced Generative Models}
\label{sec:oae}

For each zone $k$, we construct a separate symmetric orthogonality-constrained autoencoder (SOAE) following the method described in~\cite{brivio_deep_2025, otto_learning_2023}, yielding an encoder that is the decoder's left inverse. We chose this constrained autoencoder rather than a conventional one because, in addition to the left-inverse property, it comes with a provable error bound~\cite{brivio_deep_2025}. Both features are advantageous when a regressor uses the latent variables directly as features and when they serve as generative parameters for sampling new geometries. Moreover, the local and global surrogates use coordinates derived from the same reduction method, so differences in reduction quality do not bias the comparison. Following~\cite{brivio_deep_2025}, we take a fixed layer skeleton with sizes $n_k = n_0^{(k)} > n_1^{(k)} \ge \dots \ge n_{p}^{(k)} = r_k$, and select a fixed invertible, bi-Lipschitz activation $\rho:\mathbb{R}\to\mathbb{R}$---in this case, the {hyperbolic activation} introduced in~\cite{brivio_deep_2025}, denoted $\rho=\mathrm{HypAct}_\theta$. Unlike the standard hyperbolic tangent, which saturates and is therefore not surjective (and so not invertible) on $\mathbb{R}$, $\mathrm{HypAct}_\theta$ is a modified, globally bi-Lipschitz map with the same S-shaped, {odd} profile, satisfying $\rho(-t)=-\rho(t)$ for all $t\in\mathbb{R}$ (and in particular $\rho(0)=0$), and thus defines a true bijection from $\mathbb{R}$ onto itself. This invertibility is essential, since it lets the decoder use $\rho^{-1}$ as the exact algebraic inverse of the encoder's nonlinearity, rather than relying on a separately trained mirror network.

The autoencoder is defined by weight matrices $\mathbf{E}_j \in \mathbb{R}^{n_j^{(k)}\times n_{j-1}^{(k)}}$, $\mathbf{D}_j \in \mathbb{R}^{n_{j-1}^{(k)}\times n_j^{(k)}}$ and bias vectors $\mathbf{e}_j \in \mathbb{R}^{n_j^{(k)}}$, $\mathbf{d}_j \in \mathbb{R}^{n_{j-1}^{(k)}}$, for $j=1,\dots,p$. The encoder $E_{\theta_k}:\mathbb{R}^{n_k}\to\mathbb{R}^{r_k}$ and the decoder $D_{\phi_k}:\mathbb{R}^{r_k}\to\mathbb{R}^{n_k}$ are given by the compositions
\begin{align}
  E_{\theta_k}(\mathbf{x}^{(k)}) &:= (e_p \circ \cdots \circ e_1)\!\left(\mathbf{x}^{(k)}\right),
  && e_j : \mathbf{h} \mapsto \rho\!\left(\mathbf{E}_j\mathbf{h} + \mathbf{e}_j\right), \\
  D_{\phi_k}(\mathbf{z}) &:= (d_1 \circ \cdots \circ d_p)(\mathbf{z}),
  && d_j : \mathbf{h} \mapsto \mathbf{D}_j\, \rho^{-1}(\mathbf{h}) + \mathbf{d}_j.
\end{align}
As described in~\cite{brivio_deep_2025}, the decoder first inverts each encoder nonlinearity using $\rho^{-1}$ and then applies the corresponding affine map $\mathbf{h}\mapsto\mathbf{D}_j\mathbf{h}+\mathbf{d}_j$. The encoder and decoder thus constitute two complementary parts of a single invertible structure, rather than two separately parameterised networks. Orthogonality constraints are applied to the linear operators, $\mathbf{E}_j \in \mathscr{O}_{n_{j-1}^{(k)},n_j^{(k)}}$ (in other words, $\mathbf{E}_j\mathbf{E}_j^{\top} = I_{n_j^{(k)}}$), with the decoder weights tied to the encoder ones via $\mathbf{D}_j = \mathbf{E}_j^{\top}$ and the biases tied through $\mathbf{E}_j\mathbf{d}_j = -\mathbf{e}_j$. Given these constraints, the reconstruction error of the composite mapping $\Phi_k:= D_{\phi_k}\circ E_{\theta_k}$ can be written, layer by layer, in terms of the classical linear reduction error, as stated in~\cite[Theorem~2.2]{brivio_deep_2025}.

As indicated in~\cite{brivio_deep_2025}, the conditions $\mathbf{E}_j\mathbf{E}_j^{\top} = I_{n_j^{(k)}}$, $\mathbf{D}_j=\mathbf{E}_j^{\top}$ and $\mathbf{E}_j\mathbf{d}_j = -\mathbf{e}_j$, together with $\rho\circ\rho^{-1}=\mathrm{id}$, imply that each encoder layer exactly reverses its associated decoder layer, that is, $e_j\circ d_j=\mathrm{id}$. Thus, on the latent space, the encoder is a left inverse of the decoder: $E_{\theta_k}\circ D_{\phi_k} = \mathrm{id}_{\mathbb{R}^{r_k}}$. As a result, considered as a map on $\mathbb{R}^{n_k}$, $\Phi_k$ is idempotent, in the sense that $\Phi_k\circ\Phi_k=\Phi_k$: once a point has been mapped into the set of points reachable by the autoencoder, applying the encode--decode process once more leaves it unchanged. However, the fact that $\Phi_k$ is idempotent does not, by itself, ensure that it is the identity on the relevant {data}.

If we look at the FFD map described in Section~\ref{sec:ffd}, the deformed zone geometries are contained within an affine subspace whose dimension is at most the number of free control weights (specifically $3(L_k-1)(M_k-1)(N_k-1)$ in the case of a volumetric lattice and $2(L_k-1)(M_k-1)$ in the case of a planar one). The volume correction in Section~\ref{sec:volume} only alters these weights, so the corrected geometries remain in the same affine subspace and, in principle, a linear code of at least this dimension could represent each of them exactly. The correction, however, is data-dependent since its step size depends nonlinearly on the current geometry via $V_k$, and as a result the admissible volume-consistent deformations do not fill the entire affine subspace but instead lie on a curved submanifold within it; for the much smaller latent dimensions that are of interest here, a linear code cannot exactly follow this submanifold. We therefore treat the volume algorithm as a layer $A_k$ added at the end of the decoder $D_{\phi_k}$, so the generative map used throughout Section~\ref{sec:results} becomes $A_k\circ\Phi_k$ rather than $\Phi_k$ alone. Since $A_k$ is itself a (data-dependent, nonlinear) projection onto the volume-constrained submanifold, this composition guarantees exact volume consistency on the decoder side. Still, it also means that $A_k\circ\Phi_k$ is no longer idempotent in the sense previously established for $\Phi_k$.

\subsubsection{Modified EYS initialisation}

Instead of random weight initialisation, we use a modified EYS initialisation procedure described in~\cite{brivio_deep_2025}, in which we fix the layers one after another in a greedy manner by applying (iterated) POD/SVD to the centred data as it passes through the network. More precisely, at layer $j$, once the outputs of layers $1,\dots,j-1$ on the training snapshots are available, we define $\mathbf{E}_j$ as the transpose of the first $n_j^{(k)}$ left singular vectors of the covariance of that layer's input. Thus, each linear map $\mathbf{E}_j$ achieves the EYS-optimal rank-$n_j^{(k)}$ linear compression of its own input, and we ensure tied-weight orthogonality by setting $\mathbf{D}_j=\mathbf{E}_j^{\top}$. Unlike in~\cite{brivio_deep_2025}, we set {only the first-layer biases to be non-zero}: we choose $\mathbf{d}_1=\bar{\mathbf{x}}^{(k)}$, where $\bar{\mathbf{x}}^{(k)}$ is the sample mean of the snapshots in zone $k$, and the associated tied bias is $\mathbf{e}_1=-\mathbf{E}_1\bar{\mathbf{x}}^{(k)}$, so that the first layer operates on centred data, $\mathbf{E}_1\mathbf{x}^{(k)}+\mathbf{e}_1=\mathbf{E}_1(\mathbf{x}^{(k)}-\bar{\mathbf{x}}^{(k)})$. All the other biases are set to zero, that is, $\mathbf{e}_j=\mathbf{0}$ and $\mathbf{d}_j=\mathbf{0}$ for $j=2,\dots,p$; this is a modelling choice of ours, motivated by the odd symmetry of $\rho$ (for centred, symmetrically distributed inputs, an odd activation preserves the zero mean). Because $\rho(0)=0$, a linear map with zero bias followed by $\rho$ leaves the origin unchanged, $e_j(\mathbf{0})=\mathbf{0}$, and the same reasoning gives $d_j(\mathbf{0})=\mathbf{0}$ for $j\ge 2$. Consequently, the mean snapshot is mapped to the origin in code space and the origin is mapped back to the mean: $E_{\theta_k}(\bar{\mathbf{x}}^{(k)})=\mathbf{0}$ and $D_{\phi_k}(\mathbf{0})=\bar{\mathbf{x}}^{(k)}$.

When the encoder $E_{\theta_k}$ is applied to the zone-$k$ portion of the deformed mesh, $\mathbf{x}^{(k)} = \mathcal{T}_k(\mathbf{x}^{0,(k)};\boldsymbol{\mu}^{(k)})$, it yields the local reduced generative coordinates $\mathbf{z}^{(k)} \in \mathbb{R}^{r_k}$. Concatenating these vectors over all zones gives the local reduced representation $\mathbf{z} = \left(\mathbf{z}^{(1)},\dots,\mathbf{z}^{(K)}\right) \in \mathbb{R}^{r}$, where $r = \sum_k r_k$.

\subsection{Distributional Consistency of the Generative Model}
\label{sec:kl}

For each zone $k$, the zone-wise pipeline specifies a sequence of pushforward measures. Initially, the distribution $P_{\mu}^{(k)}$ on the FFD weights $\boldsymbol{\mu}^{(k)}$ is passed through the FFD map $\mathcal{T}_k(\mathbf{x}^{0,(k)};\cdot)$, resulting in a distribution over the deformed zone geometries, namely $P_x^{(k)}:= \mathcal{T}_k(\mathbf{x}^{0,(k)};\cdot)_{\#}P_{\mu}^{(k)}$. Then, the encoder pushes $P_x^{(k)}$ forward to give a distribution on the reduced coordinates, $P_z^{(k)} := (E_{\theta_k})_{\#}P_x^{(k)}$. The decoder subsequently maps $P_z^{(k)}$ to a reconstructed distribution over meshes, $P_{\hat{x}}^{(k)} := (A_{k} \circ D_{\phi_k})_{\#}P_z^{(k)} = (A_{k}\circ \Phi_k)_{\#}P_x^{(k)}$, where $\Phi_k = D_{\phi_k}\circ E_{\theta_k}$. For the generative model to be reliable---that is, so that samples obtained by decoding in the reduced space give rise to geometries which are statistically similar to those produced directly by means of FFD---we need $P_{\hat{x}}^{(k)}$ to be close to $P_x^{(k)}$. The degree of closeness is measured by the 2-Wasserstein distance, and recall the simple coupling argument showing it is upper-bounded by the autoencoder's mean-squared reconstruction error, without assuming anything about $P_x^{(k)}$.

If $\nu_1$ and $\nu_2$ are two probability measures on $\mathbb{R}^{n_k}$ with finite second moments, their 2-Wasserstein distance is defined by
\begin{equation}
  W_2(\nu_1,\nu_2) := \left(\inf_{\pi \in \Pi(\nu_1,\nu_2)}
  \int \|\mathbf{u}-\mathbf{v}\|_2^2 \, d\pi(\mathbf{u},\mathbf{v})\right)^{1/2},
\end{equation}
where $\Pi(\nu_1,\nu_2)$ denotes the set of all couplings between $\nu_1$ and $\nu_2$, that is to say all probability measures on $\mathbb{R}^{n_k}\times\mathbb{R}^{n_k}$ whose marginals are $\nu_1$ and $\nu_2$.

\begin{proposition}
\label{prop:w2}
Suppose that $P_x^{(k)}$ has a finite second moment and let $\boldsymbol{\varepsilon}(\mathbf{x}) := \mathbf{x} - A_{k}(\Phi_k(\mathbf{x}))$ be the pointwise reconstruction residual. Then
\begin{equation}
  W_2\!\left(P_x^{(k)},\, P_{\hat{x}}^{(k)}\right) \;\le\;
  \left(\mathbb{E}_{\mathbf{x}\sim P_x^{(k)}}\!\left[
  \left\|\boldsymbol{\varepsilon}(\mathbf{x})\right\|_2^2\right]\right)^{1/2}
  \;=\; \sqrt{\mathcal{L}_{\mathrm{rec}}^{(k)}},
\end{equation}
where $\mathcal{L}_{\mathrm{rec}}^{(k)} = \mathbb{E}_{P_x^{(k)}}\!\left[\|\mathbf{x}-A_{k}(\Phi_k(\mathbf{x}))\|_2^2\right]$.
\end{proposition}

\begin{proof}
Let $X$ have distribution $P_x^{(k)}$ and consider the random pair $(X, A_k(\Phi_k(X)))$. Since $A_k \circ \Phi_k$ transports $P_x^{(k)}$ to $P_{\hat{x}}^{(k)}$ by definition, the law $\pi := \mathrm{Law}(X, A_k(\Phi_k(X)))$ constitutes a valid coupling of $P_x^{(k)}$ and $P_{\hat{x}}^{(k)}$, that is to say $\pi \in \Pi\!\left(P_x^{(k)}, P_{\hat{x}}^{(k)}\right)$. Since $W_2$ is defined as the infimum over all such couplings, the transport cost of this particular coupling serves as an upper bound:
\begin{equation}
  W_2\!\left(P_x^{(k)},P_{\hat{x}}^{(k)}\right)^2
  \le \int \|\mathbf{u}-\mathbf{v}\|_2^2 \, d\pi(\mathbf{u},\mathbf{v})
  = \mathbb{E}_{X\sim P_x^{(k)}}\!\left[\|X - A_{k}(\Phi_k(X))\|_2^2\right]
  = \mathcal{L}_{\mathrm{rec}}^{(k)}.
\end{equation}
We obtain the bound by taking square roots.
\end{proof}

In the workflow, we use the 600 FFD-corrected geometries when carrying out the modified EYS initialisation and select the dimension $n_{j}^{(k)}$ to obtain an adequate balance between the size of $r_{k}$ (as smaller values can enhance ROM performance by mitigating the curse of dimensionality) and the reconstruction error. We do not perform any additional training after this modified EYS initialisation, which may also help prevent overfitting to the training set. Avoiding further training is expected to reduce computational demand compared with other neural-network-based methods in the literature (e.g.,~\cite{padula_generative_2024}), with costs similar to those of active subspaces.

\subsection{Kernel Ridge Regression on Reduced Coordinates}
\label{sec:krr}

Starting with $N$ sampled deformation parameters $\boldsymbol{\mu}_1,\dots,\boldsymbol{\mu}_N$, we first create the corresponding deformed meshes by using the zone-wise FFD mapping described in Section~\ref{sec:ffd}. Each deformed mesh is then encoded into a reduced coordinate $\mathbf{z}_i \in \mathbb{R}^r$ ($i = 1,\dots, N$) through the zone-wise autoencoders presented in Section~\ref{sec:oae}; in the global baseline, the zone-wise coordinates are concatenated. We then apply a full-order solver to each deformed mesh to compute multiple quantities of interest (QoIs). We focus on one of these (the multiple-output case can be handled straightforwardly), obtaining outputs $y_i \in \mathbb{R}$, $i = 1,\dots, N$. Finally, we perform Kernel Ridge Regression (KRR) of $y$ on $\mathbf{z}$.

Let $k(\cdot,\cdot) : \mathbb{R}^r \times \mathbb{R}^r \to \mathbb{R}$ denote a positive-definite kernel, such as the squared-exponential kernel
\begin{equation}
  k(\mathbf{z},\mathbf{z}') =
  \exp\!\left(-\frac{\|\mathbf{z}-\mathbf{z}'\|_2^2}{2}\right).
\end{equation}
Throughout this manuscript, we will also consider the Mat\'ern kernel
\begin{equation}
  k(\mathbf{z},\mathbf{z}') =
  \left(1+\sqrt{3}\,\|\mathbf{z}-\mathbf{z}'\|_2\right)
  \exp\!\left(-\sqrt{3}\,\|\mathbf{z}-\mathbf{z}'\|_2\right),
\end{equation}
as well as the rational quadratic kernel
\begin{equation}
  k(\mathbf{z},\mathbf{z}') =
  \left(1+\frac{\|\mathbf{z}-\mathbf{z}'\|_2^2}{2}\right)^{-1}.
\end{equation}
We construct the Gram matrix $K \in \mathbb{R}^{N\times N}$ with entries $K_{ij} = k(\mathbf{z}_i,\mathbf{z}_j)$ and define the target vector $\mathbf{y} = (y_1,\dots,y_N)^{\top}$. The KRR estimator is then obtained by solving
\begin{equation}
  \boldsymbol{\alpha} = \operatorname*{argmin}_{\boldsymbol{\alpha}\in\mathbb{R}^N}
  \left\|\mathbf{y} - K\boldsymbol{\alpha}\right\|_2^2
  + \lambda\, \boldsymbol{\alpha}^{\top}K\boldsymbol{\alpha},
  \qquad
  \boldsymbol{\alpha} = (K+\lambda I)^{-1}\mathbf{y},
\end{equation}
where $\lambda > 0$ is the ridge regularisation parameter; the QoI at a new reduced coordinate $\mathbf{z}_*$ is then predicted as
\begin{equation}
  \hat{y}(\mathbf{z}_*) = \mathbf{k}_*^{\top}(K+\lambda I)^{-1}\mathbf{y},
  \qquad
  \mathbf{k}_* = \left(k(\mathbf{z}_*,\mathbf{z}_1),\dots,
  k(\mathbf{z}_*,\mathbf{z}_N)\right)^{\!\top}.
\end{equation}

With the smoothing (hat) matrix defined as $H = K(K+\lambda I)^{-1}$, the leave-one-out prediction at the $i$-th training input can be written in closed form as
\begin{equation}
  \hat{y}_{-i}(\mathbf{z}_i) = y_i -
  \frac{\left[\mathbf{y}-H\mathbf{y}\right]_i}{1-H_{ii}},
  \qquad \text{which yields} \qquad
  e_i^{\mathrm{LOO}} := y_i - \hat{y}_{-i}(\mathbf{z}_i)
  = \frac{y_i - \hat{y}(\mathbf{z}_i)}{1-H_{ii}}.
\end{equation}
Hence the LOOCV approximation of the generalisation error,
\begin{equation}
  \mathrm{CV} = \frac{1}{N}\sum_{i=1}^{N} \left(e_i^{\mathrm{LOO}}\right)^2,
\end{equation}
can be obtained from a single trained model instead of retraining the model $N$ times. We apply this estimator to systematically assess and compare the predictive accuracy of several KRR variants: models trained independently on the local, zone-specific coordinates for each QoI, and a single KRR model trained on the concatenated coordinates and all QoIs.

We are interested in universal kernels, that is, those for which it has been established~\cite{steinwart_support_2008} that, when the inputs are drawn i.i.d.\ from a distribution with a finite second moment (as in our case), the KRR excess risk converges in probability to $0$ as the sample size tends to infinity, provided that the regularisation parameter $\lambda$ tends to $0$ at a sufficiently slow rate. Under the same conditions, the LOOCV error is an almost unbiased estimate of the generalisation error and tends to it as the number of samples goes to infinity~\cite{bousquet_stability_2002}.

\section{Application and Results}
\label{sec:results}

We assess the proposed zone-wise pipeline on two benchmark cases computed with OpenFOAM. In each case, the mesh can be naturally divided into independently deformable zones, and the vector-valued quantity of interest (QoI) has one component per zone. For both problems, we generate $600$ zone-wise FFD shape realisations using a low-cost, entirely geometric, volume-preserving method (see Section~\ref{sec:volume}); we then use these $600$ shapes to construct the zone-wise SOAEs via the modified EYS initialisation (Section~\ref{sec:oae}). To assess the SOAE on unseen geometries, we generate a further $100$ FFD shapes disjoint from the training set. We process these directly with the more expensive full-order CFD solver, yielding the FFD-based labelled dataset; we also encode and decode them with the trained SOAEs (with the volume-preserving layer $A_k$), and then simulate the decoded geometries, yielding the SOAE-based labelled dataset. In total, we therefore carry out $200$ full-order simulations per test case. The number of shapes available for constructing the autoencoder is thus six times greater than the size of each labelled dataset, reflecting the usual discrepancy between the low cost of geometry generation and the high cost of physics simulations, and motivating a low-dimensional, sample-efficient surrogate input representation.

\subsection{Description of the Test Cases}

\subsubsection{Two-Cylinder Dam Break}
\label{sec:case_dambreak}
\begin{figure}[t]
  \centering
  \includegraphics[width=\textwidth]{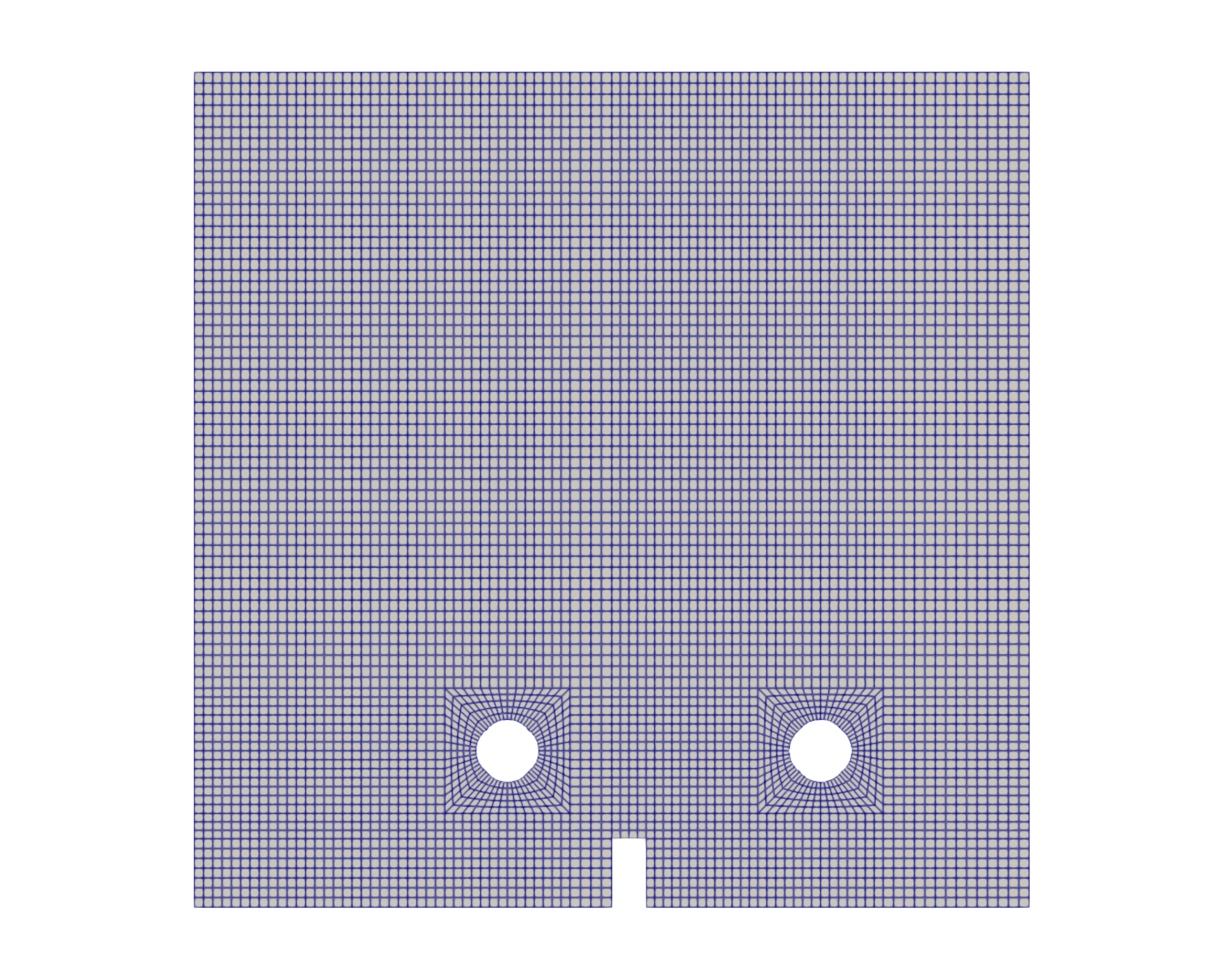}
  \caption{Computational mesh for the two-cylinder dam-break test case.}
  \label{fig:2dmesh}
\end{figure}

The standard OpenFOAM \texttt{damBreak} tutorial (\url{https://www.openfoam.com/documentation/tutorial-guide/4-multiphase-flow/4.1-breaking-of-a-dam}) is extended here by including two separately parameterised circular obstacles. The computational domain is a rectangular tank with a small obstacle on its floor, discretised as a thin three-dimensional slab with symmetry-plane conditions (\texttt{symmetryPlane}) on its front and rear faces. At $t=0$, a water column is released on the left side of the tank, flows over the floor obstacle and then hits two circular cylinders (the patches \texttt{circleLeft} and \texttt{circleRight}) situated along its path. The computational mesh is shown in Fig.~\ref{fig:2dmesh}.

The flow is described by the incompressible, isothermal two-phase Navier--Stokes equations, using the Volume-of-Fluid (VOF) method implemented in \texttt{interFoam}. Let $\alpha\in[0,1]$ denote the water volume fraction. The density and dynamic viscosity of the mixture are given by $\rho=\alpha\rho_w+(1-\alpha)\rho_a$ and $\mu=\alpha\mu_w+(1-\alpha)\mu_a$, respectively (for water: $\rho_w=1000\,\mathrm{kg/m^3}$, $\nu_w=10^{-6}\,\mathrm{m^2/s}$; for air: $\rho_a=1\,\mathrm{kg/m^3}$, $\nu_a=1.48\times10^{-5}\,\mathrm{m^2/s}$; surface tension $\sigma=0.07\,\mathrm{N/m}$). The volume fraction $\alpha$ is then transported according to
\begin{equation}
  \frac{\partial \alpha}{\partial t} + \nabla\cdot(\mathbf{u}\,\alpha)
  + \nabla\cdot\bigl(\mathbf{u}_r\,\alpha(1-\alpha)\bigr) = 0,
\end{equation}
with the artificial compression term (relative velocity $\mathbf{u}_r$) counteracting numerical smearing of the interface, while mass and momentum conservation for the mixture read
\begin{equation}
  \nabla\cdot\mathbf{u} = 0, \qquad
  \frac{\partial(\rho\mathbf{u})}{\partial t}
  + \nabla\cdot(\rho\,\mathbf{u}\otimes\mathbf{u})
  = -\nabla p_{rgh} - \bigl(\mathbf{g}\cdot\mathbf{x}\bigr)\nabla\rho
  + \nabla\cdot\Bigl[\mu\bigl(\nabla\mathbf{u}+\nabla\mathbf{u}^{\top}\bigr)\Bigr]
  + \sigma\kappa\nabla\alpha,
\end{equation}
where $p_{rgh}=p-\rho\,\mathbf{g}\cdot\mathbf{x}$ is the pressure with the hydrostatic part removed, as solved for by \texttt{interFoam}, $\mathbf{g}=(0,-9.81,0)\,\mathrm{m/s^2}$, and $\kappa=-\nabla\cdot(\nabla\alpha/|\nabla\alpha|)$ is the interface curvature. The equations are advanced up to $t_{\mathrm{end}}=3\,\mathrm{s}$ by means of the PIMPLE algorithm, with an adaptive time step limited by $\mathrm{Co}_{\max}=1$, no-slip conditions on all the walls and on both cylinders, and a free (\texttt{atmosphere}) boundary at the top.

\begin{figure}[t]
  \centering
  \includegraphics[width=\textwidth]{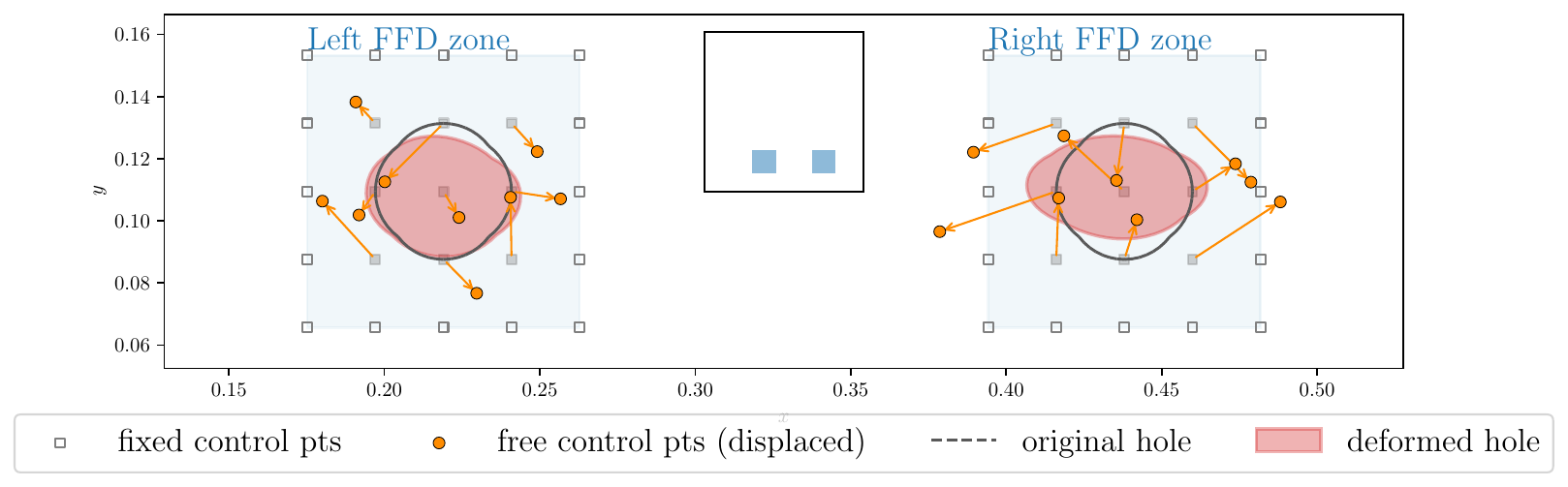}
  \caption{Two-cylinder dam break: FFD zones, control lattice ($5\times5$, with the interior $3\times3$ free) and a deformation sample for both circular holes.}
  \label{fig:2dffd}
\end{figure}

We consider each cylinder as a separate FFD zone. To this end, we construct a $5\times5$ planar Bernstein lattice over the bounding box of the cylinder, fix the outer layer of control points (so that they have zero displacement), and allow the $3\times3=9$ inner control points to move freely in both in-plane directions, which gives rise to $18$ unconstrained shape variables per zone. Since the obstacles are constant extrusions along the (short) symmetry axis, enforcing volume conservation is equivalent to preserving the in-plane cross-sectional area given by Eq.~\eqref{eq:area2d}---that is, the $k=2$ case from Section~\ref{sec:volume}. We thus use Algorithm~\ref{alg:volproj} with $k=2$ and $n=1$, i.e., one correction of the $x$-weights, which recovers the reference cross-sectional area after the unconstrained in-plane deformation. Consequently, all sampled cylinder cross-sections preserve the undeformed discrete cylinder area to machine precision. Fig.~\ref {fig:2dffd} shows an example of the deformation.

We sample the $18$ free weights of each cylinder independently and uniformly from $[-0.23,0.23]$, in coordinates normalised to the cylinder's bounding box, then correct them with Algorithm~\ref{alg:volproj}.

The zone-wise SOAE (Section~\ref{sec:oae}), trained on the full set of $600$ sampled geometries with the modified EYS initialisation described in Section~\ref{sec:oae}, encodes each cylinder's boundary into a $5$-dimensional local latent code. The QoI is the time-averaged drag coefficient $C_d$ of each cylinder ($\mathrm{magUInf}=1.3$, $l_{\mathrm{ref}}=0.15$, $A_{\mathrm{ref}}=0.7$), assembled into $\mathbf{y}=(C_d^{\mathrm{left}},C_d^{\mathrm{right}})\in\mathbb{R}^2$.

\subsubsection{Eight-Sphere Cube}
\label{sec:case_spheres}

\begin{figure}[t]
  \centering
  \includegraphics[width=\textwidth]{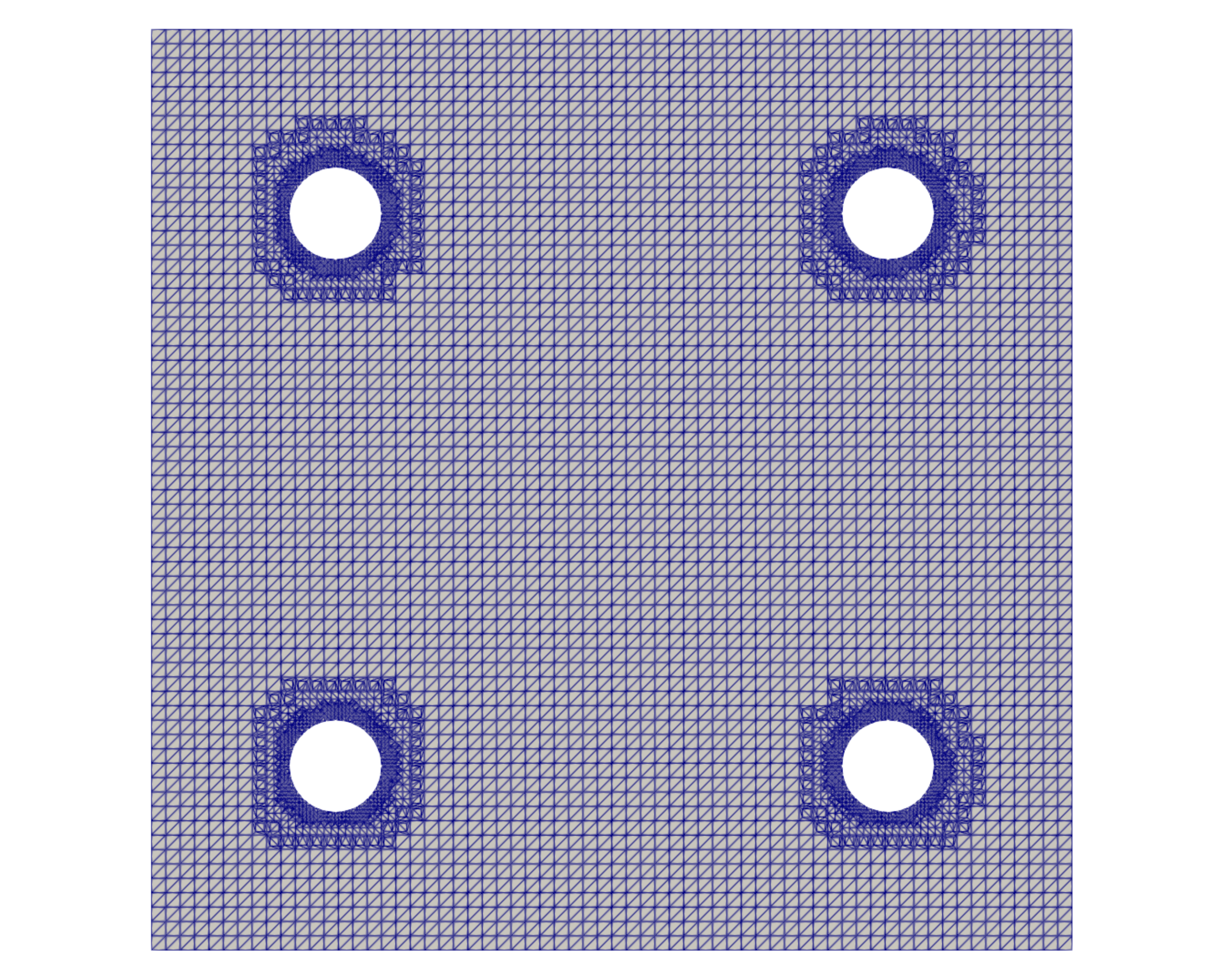}
  \caption{Computational mesh of the eight-sphere cube test case, intersected by the plane $z=0.6$.}
  \label{fig:3dmesh}
\end{figure}

The second test case uses the cube $[-1,1]^3$ with eight spherical voids of radius $R=0.1$ situated close to the corners, with centres at $(\pm0.6,\pm0.6,\pm0.6)$. Each sphere has a clearance of $0.3$ from the three adjacent faces of the cube, and adjacent spheres have a surface-to-surface distance of $1.0$; as a result, the cavities do not overlap and do not influence each other. The initial background mesh is a $64^3$ \texttt{blockMesh} cube, which we then trim with \texttt{snappyHexMesh}, adding level-2 refinement around the spherical surfaces. The resulting mesh consists of $357\,647$ general polyhedral cells, whose faces correspond exactly to the consistently oriented polygons with an arbitrary number of vertices described in Section~\ref{sec:volume}. Fig.~\ref {fig:3dmesh} shows a slice of the mesh at the plane $z=0.6$.

\begin{figure}[t]
  \centering
  \includegraphics[width=\textwidth]{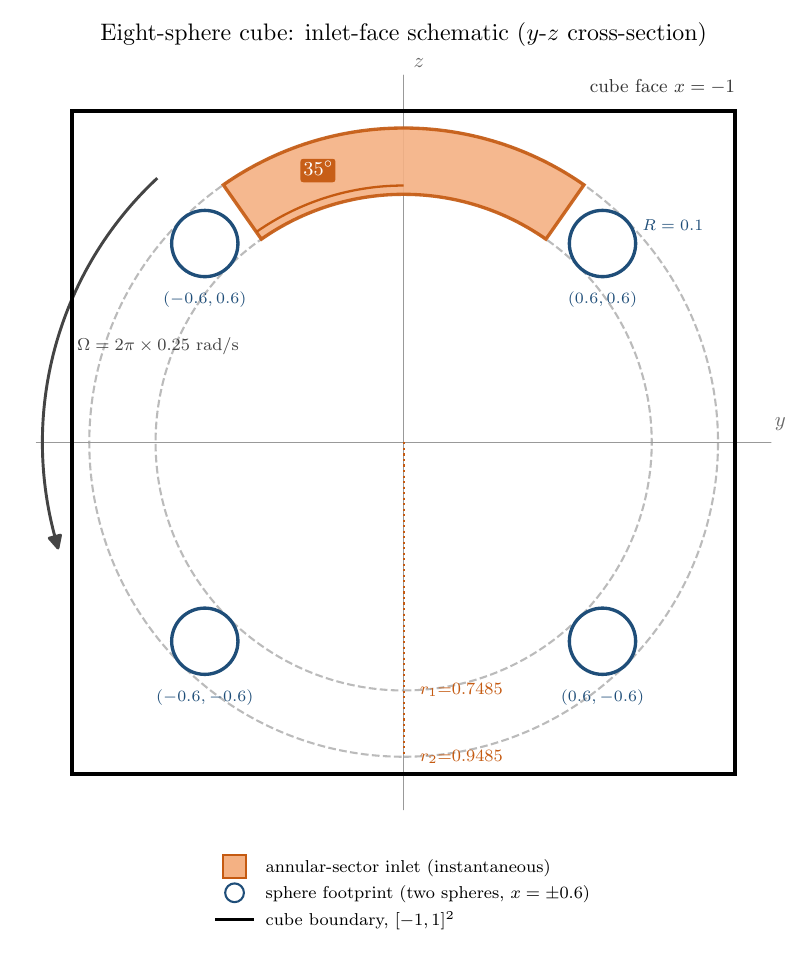}
  \caption{Schematic $y$--$z$ cross-section of the inlet face of the eight-sphere cube, showing the current position of the rotating annular-sector inlet (orange) relative to the four nearest sphere footprints (each footprint corresponding to the pair of spheres at $x=\pm0.6$ sharing that $(y,z)$ coordinate); the dashed circles show the inner and outer radii traced by the sector as it rotates at angular speed $\Omega$.}
  \label{fig:annulus}
\end{figure}

The flow is described by the single-phase, incompressible, laminar Navier--Stokes equations,
\begin{equation}
  \nabla\cdot\mathbf{u} = 0, \qquad
  \frac{\partial\mathbf{u}}{\partial t}
  + \nabla\cdot(\mathbf{u}\otimes\mathbf{u})
  = -\nabla p + \nu\,\nabla^2\mathbf{u},
\end{equation}
where $\mathbf{u}$ is the velocity field, $p$ is the kinematic pressure, and the kinematic viscosity is constant, equal to $\nu=10^{-4}\,\mathrm{m^2/s}$. We solve the system with \texttt{icoFoam} (PISO scheme with two pressure correctors and one non-orthogonal correction). A rotating annular-sector inflow drives it: a unit-magnitude velocity is applied only within an angular sector of half-angle $35^\circ$ in the annulus $r\in[0.7485,0.9485]$ centred on the $x$-axis. This sector rotates at $\Omega=2\pi\times0.25\,\mathrm{rad/s}$ (i.e., $0.25$ revolutions per second), so at any given time only some of the eight holes are exposed to a strong inflow jet. We apply no-slip boundary conditions to the cube walls and all eight spherical surfaces. The inlet-face configuration is illustrated in Fig.~\ref{fig:annulus}: the annulus radii are chosen so that the four sphere footprints closest to the inlet face are entirely contained within the swept radial band, ensuring each is struck directly by the jet once per revolution.

\begin{figure}[t]
  \centering
  \includegraphics[width=\textwidth]{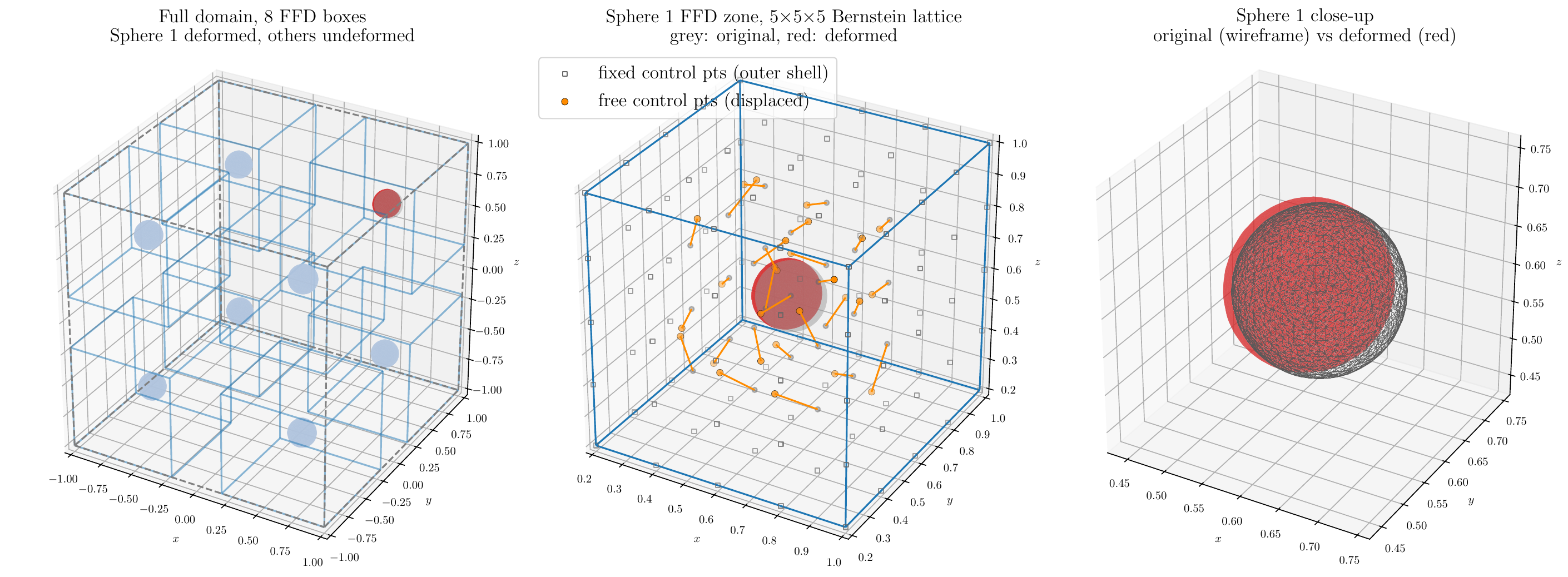}
  \caption{Eight-sphere cube: FFD zones, control lattice and a volume-preserving deformation example.}
  \label{fig:3dffd}
\end{figure}

Each sphere defines an independent FFD region, modelled as a $5\times5\times5$ Bernstein lattice built on the sphere's local bounding box (with a half-width of $0.4$). Since the outer shell of control points is kept fixed, the remaining $3\times3\times3=27$ free 3D control vectors are unconstrained, giving $81$ basic shape parameters per region. Fig.~\ref{fig:3dffd} shows an example of the deformation.

To conserve volume, each of the $600$ weight vectors per sphere, drawn uniformly from $[-0.10,0.10]^{81}$, is corrected using Algorithm~\ref{alg:volproj} with $k=3$ and $n=3$ (in the order $x,y,z$) before the deformation is applied. The face area vectors $\mathbf{S}_f$ and the volume are computed facet by facet from the polygonal boundary faces of the sphere by means of Eq.~\eqref{eq:vol3d}, without any triangulation. As a result, each deformed sphere matches, to machine precision, the volume $V_0$ of the undeformed discrete sphere, which is close to but not exactly equal to $\tfrac{4}{3}\pi R^3$. A zone-wise SOAE, built from the $600$ corrected geometries, then compresses each sphere's surface into a $5$-dimensional local latent representation. The quantity of interest is the drag coefficient $C_d$ of each of the eight spheres ($\mathrm{magUInf}=1$, $l_{\mathrm{ref}}=0.2$, $A_{\mathrm{ref}}=\pi R^2\approx0.0314$), which are stacked together to form $\mathbf{y}\in\mathbb{R}^8$.

\subsection{Qualitative Comparison of Sampled and Decoded Geometries}
\begin{figure}[t]
  \centering
  \begin{minipage}[t]{0.32\textwidth}
    \centering\textbf{Reference}\\[3pt]
    \includegraphics[width=\textwidth]{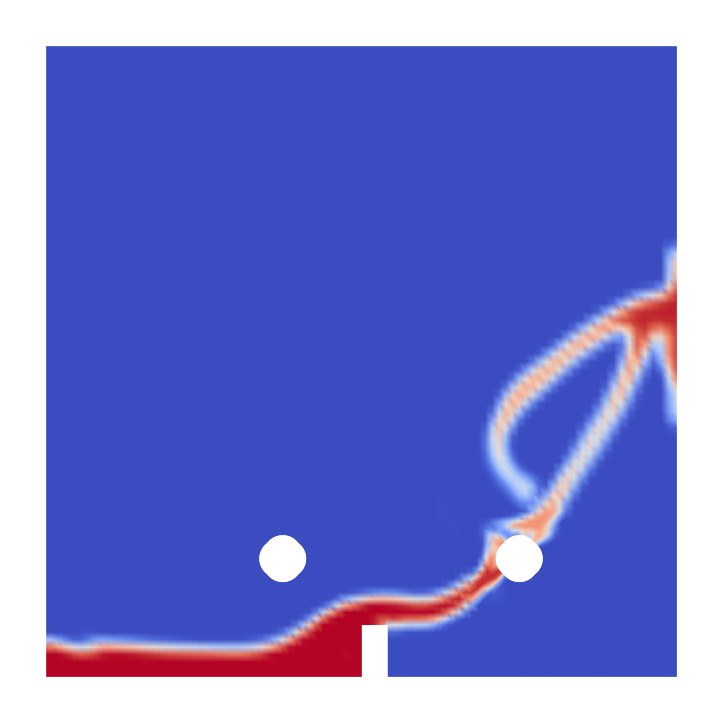}
  \end{minipage}\hfill
  \begin{minipage}[t]{0.32\textwidth}
    \centering\textbf{FFD sample}\\[3pt]
    \includegraphics[width=\textwidth]{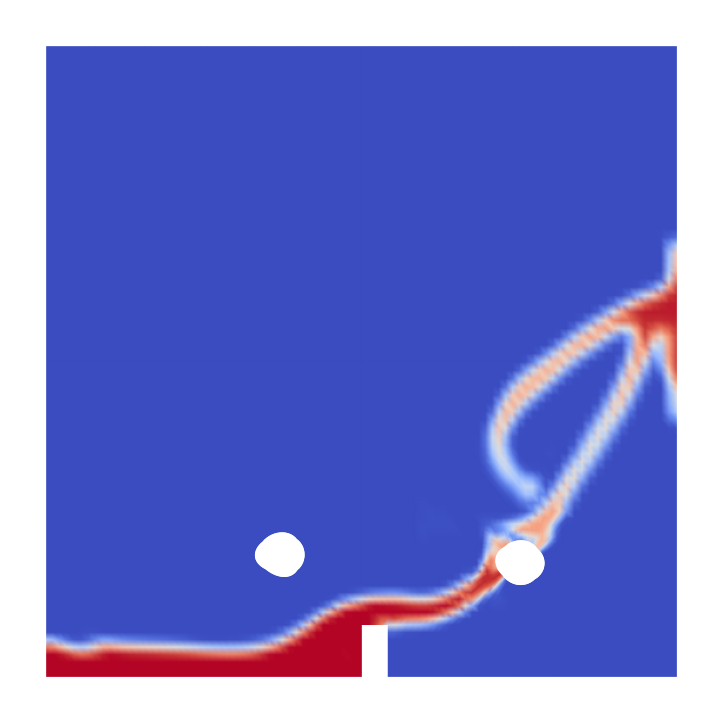}
  \end{minipage}\hfill
  \begin{minipage}[t]{0.32\textwidth}
    \centering\textbf{Decoded (OA)}\\[3pt]
    \includegraphics[width=\textwidth]{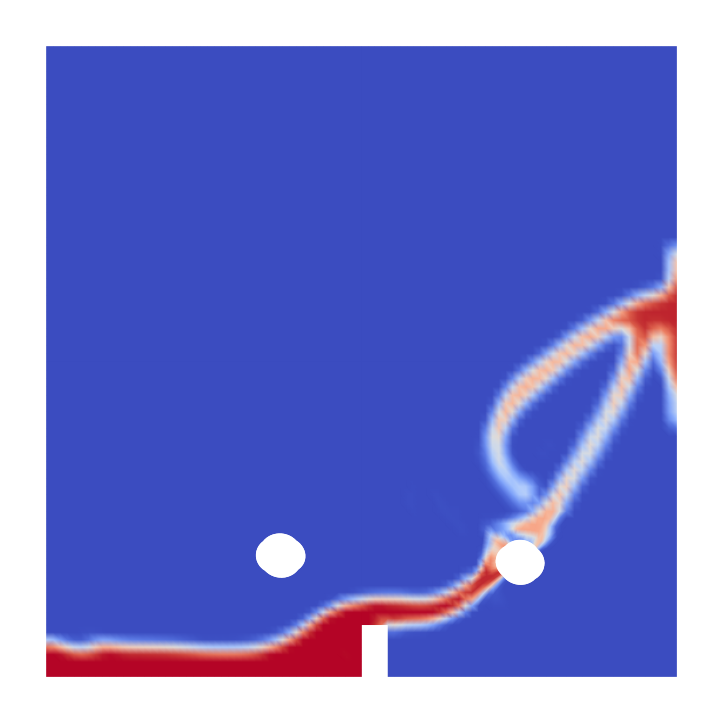}
  \end{minipage}
  \\[8pt]
  \includegraphics[width=0.65\textwidth]{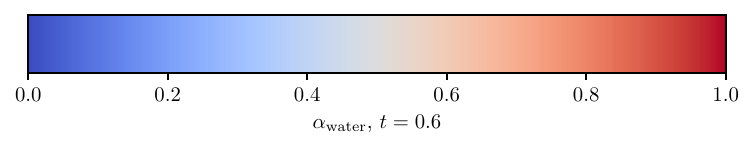}
  \caption{Two-cylinder dam break (Section~\ref{sec:case_dambreak}): phase fraction $\alpha_{\mathrm{water}}$ at $t=0.6\,\mathrm{s}$ for the reference simulation (left), a freely sampled, out-of-sample FFD geometry (centre), and the same geometry after encoding and decoding through the trained zone-wise autoencoder (right). All three panels use the same colour scale, shown below.}
  \label{fig:dambreak}
\end{figure}

\begin{figure}[t]
  \centering
  \begin{minipage}[t]{0.32\textwidth}
    \centering\textbf{Reference}\\[3pt]
    \includegraphics[width=\textwidth]{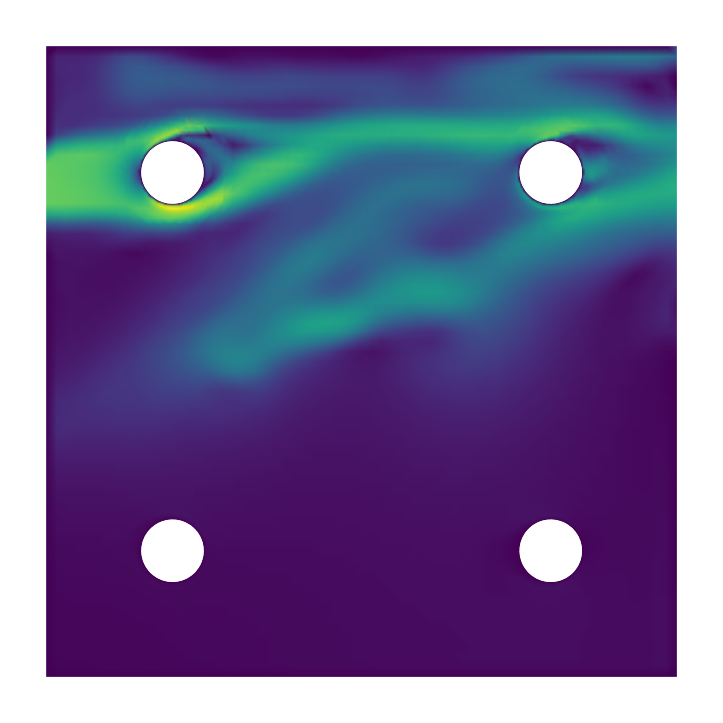}
  \end{minipage}\hfill
  \begin{minipage}[t]{0.32\textwidth}
    \centering\textbf{FFD sample}\\[3pt]
    \includegraphics[width=\textwidth]{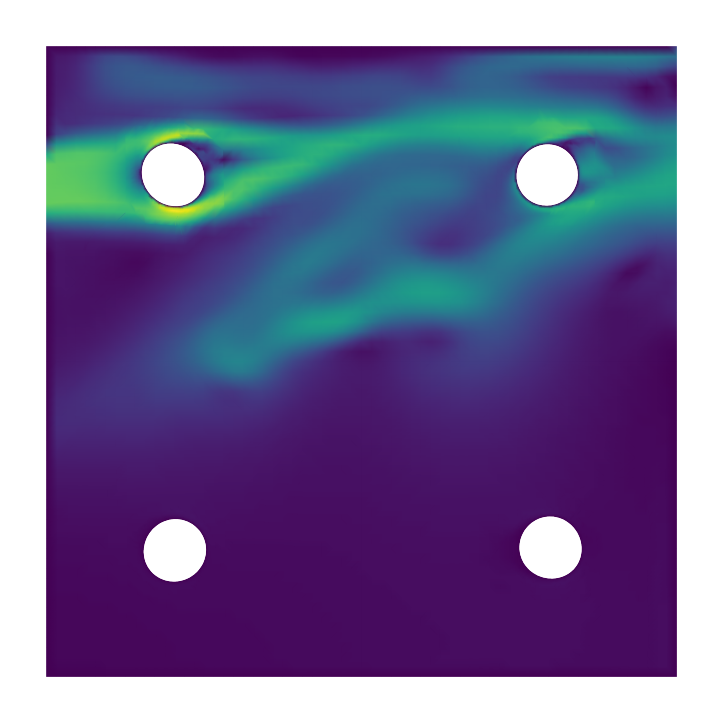}
  \end{minipage}\hfill
  \begin{minipage}[t]{0.32\textwidth}
    \centering\textbf{Decoded (OA)}\\[3pt]
    \includegraphics[width=\textwidth]{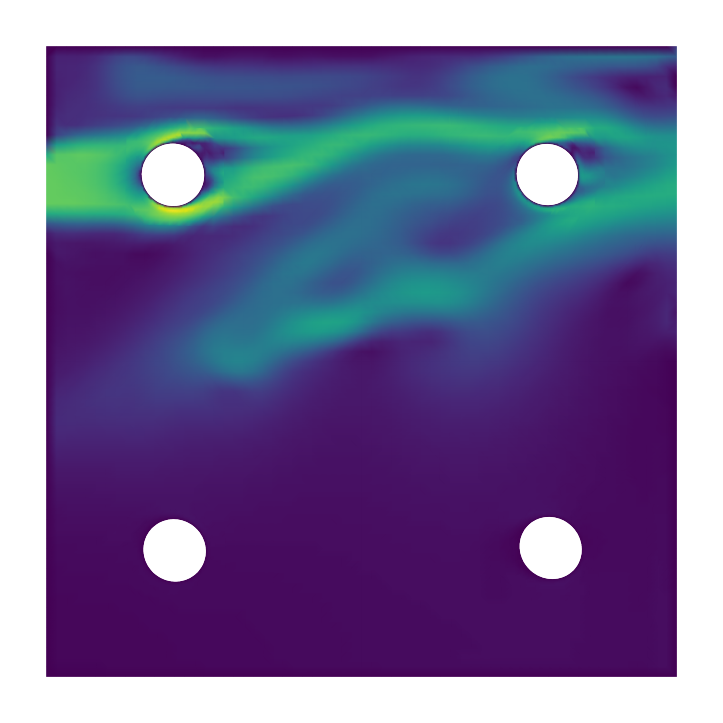}
  \end{minipage}
  \\[8pt]
  \includegraphics[width=0.65\textwidth]{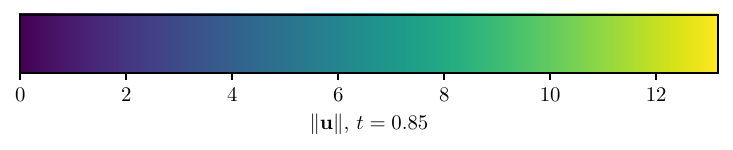}
  \caption{Eight-sphere cube (Section~\ref{sec:case_spheres}): velocity magnitude $\|\mathbf{U}\|$ at $t=0.85\,\mathrm{s}$ on the plane $z=0.6$ (which intersects the four upper spheres) for the reference simulation (left), a freely sampled, out-of-sample FFD geometry (centre), and the same geometry after it has been encoded and decoded by the trained zone-wise autoencoder (right). At this time, only a subset of the holes is active due to the rotating annular inlet. All three panels use the same colour scale, shown below.}
  \label{fig:spheres}
\end{figure}

The results shown in Figures~\ref{fig:dambreak} and~\ref{fig:spheres}, for a typical configuration of each test case, compare the reference full-order solution with those obtained from (i) an FFD geometry that has been directly sampled and (ii) the {same} FFD geometry after encoding and decoding. This geometry is not included in the training set for the $600$-shape autoencoder; the trained zone-wise autoencoder handles it, with the volume-preserving layer $A_k$ added at the end of the decoder (Section~\ref{sec:oae}). As a result, the ``OA'' panel is the reconstruction of the adjacent ``FFD sample'' panel by an autoencoder that has never seen that shape. This choice means the comparison evaluates the autoencoder's capacity to generalise to geometries it has never seen, rather than its ability to replicate a specific example. In both test cases, the three fields show no visible differences at the colour-map resolution. This is consistent with the $5$-dimensional local codes preserving enough geometric information to account for both the variability of the admissible obstacle shapes and the associated flow features (the wave run-up and splash around the two cylinders in Figure~\ref{fig:dambreak}; the jet deflection and wake shedding caused by the actively forced spheres in Figure~\ref{fig:spheres}). The fact that the volume-preserving layer $A_k$ is connected to the end of the decoder means that the decoded ('OA') geometries exactly meet the volume/area constraint stated in Section~\ref{sec:volume}, just as each "FFD sample" panel is designed to do; the two types of panel differ only because of the autoencoder's reconstruction error.

\subsection{Quantitative Comparison: Local vs.\ Global, OA vs.\ FFD}

We examine four surrogate configurations obtained by combining two binary design choices: (i) the use of {reduced} local/global coordinates (i.e.\ the $5$-dimensional SOAE codes from Section~\ref{sec:oae}) as opposed to {non-reduced} coordinates (the original FFD weights, $18$ or $81$ per zone); and (ii) the choice of a {local} KRR surrogate, in which a separate regressor is trained for each zone using only that zone's own coordinates to predict the corresponding QoI component, as opposed to a {global} surrogate, in which one regressor is trained on the concatenated coordinates from all the zones to predict the entire QoI vector at once. All four cases use the same $N=100$ labelled samples, the same leave-one-out cross-validation procedure from Section~\ref{sec:krr}, and the same three stationary kernels (the squared-exponential ``GP'', the Mat\'ern and the Rational Quadratic ``RQ'', each with the default length scale, no hyperparameter tuning and the regularisation fixed at $\lambda=0.05$); before training, the inputs and outputs are separately min--max normalised to $[0,1]$. We report the mean leave-one-out absolute error (''L1'') and its root-mean-square counterpart (''L2''), each averaged over the two (respectively eight) QoI components in the local case.

Tables~\ref{tab:dambreak} and~\ref{tab:spheres} show the results for the two test cases, with the optimal (lowest-error) setup in each row shown in bold. Both problems show two trends across all three kernels and both error metrics, except for the cases mentioned below.

First, the {reduced} coordinates perform better than the {non-reduced} ones: replacing the $18$ (respectively $81$) original FFD weights per zone with the $5$-dimensional SOAE representation reduces the error by a factor of about $1.4$ to $2.1$ in the dam-break case and by a factor of about $1.5$ to $12$ in the eight-sphere case, where the reduction reaches about one order of magnitude ($9$ to $12$ times) for the global squared-exponential and Mat\'ern surrogates. In the latter case, the high-dimensional raw parameterisation probably severely undersamples the GP and Mat\'ern kernels with only $100$ training samples.

Second, when the coordinate representation is kept fixed, {local} surrogates outperform {global} ones in every case except three L2 entries of the dam-break case (Rational Quadratic with FFD coordinates, where the two errors are practically equal, and Mat\'ern and Rational Quadratic with OA coordinates, where the global surrogate is slightly better); in the dam-break case the local--global differences are in general small: fitting a separate regressor for each zone usually results in a lower error than using one regressor on the concatenated coordinates of all the zones. This is consistent with the quantity of interest in each zone being primarily determined by that zone's shape parameters, since adding coordinates from other zones increases the input dimension without adding relevant information under a fixed data budget. It also agrees with the well-known sensitivity of kernel ridge regression to the curse of dimensionality in the input space (the number of samples required to achieve a given accuracy increases rapidly with the input dimension). For this reason, the error reduction is particularly significant in the Eight-Sphere Cube, especially for FFD (from $81\times8=648$ to $81$ inputs) and, to a lesser extent, for OA (from $40$ to $5$). Because of how the two problems are set up, the Eight-Sphere Cube is expected to be more local than the Two-Cylinder Dam Break, so the transition from a global to a local approach has a greater effect.

Combining the two, the {local, reduced} setup is the best-performing configuration in every row of Table~\ref{tab:spheres} and in four of the six rows of Table~\ref{tab:dambreak} (in the remaining two, the L2 Mat\'ern and Rational Quadratic rows, the {global, reduced} setup is slightly better), and on the eight-sphere test it outperforms the {global, non-reduced} baseline by a factor of about $4$ to $19$ (for example, L1, Mat\'ern: $0.495 \to 0.0267$). However, with the default length scale and $648$ inputs, the global, non-reduced squared-exponential and Mat\'ern surrogates are likely close to degenerate, so this baseline is weak.

\begin{table}[t]
  \centering
  \caption{Leave-one-out cross-validated regression error for the two-cylinder dam break (Section~\ref{sec:case_dambreak}), $N=100$. The best entry in each row is shown in \textbf{bold}.}
  \label{tab:dambreak}
  \begin{tabular}{llcccc}
    \toprule
    & & \multicolumn{2}{c}{FFD (18 dims/zone)} & \multicolumn{2}{c}{OA (5 dims/zone)} \\
    \cmidrule(lr){3-4} \cmidrule(lr){5-6}
    Kernel & Metric & Global & Local & Global & Local \\
    \midrule
    \multirow{2}{*}{Squared-exp.}       & L1 & 0.0789 & 0.0597 & 0.0398 & \textbf{0.0350} \\
                                        & L2 & 0.0939 & 0.0760 & 0.0522 & \textbf{0.0494} \\
    \multirow{2}{*}{Mat\'ern}           & L1 & 0.0712 & 0.0562 & 0.0344 & \textbf{0.0320} \\
                                        & L2 & 0.0839 & 0.0717 & \textbf{0.0456} & 0.0458 \\
    \multirow{2}{*}{Rational Quadratic} & L1 & 0.0518 & 0.0487 & 0.0328 & \textbf{0.0323} \\
                                        & L2 & 0.0624 & 0.0625 & \textbf{0.0419} & 0.0456 \\
    \bottomrule
  \end{tabular}
\end{table}

\begin{table}[t]
  \centering
  \caption{Leave-one-out cross-validated regression error for the eight-sphere cube (Section~\ref{sec:case_spheres}), $N=100$. The best entry in each row is shown in \textbf{bold}.}
  \label{tab:spheres}
  \begin{tabular}{llcccc}
    \toprule
    & & \multicolumn{2}{c}{FFD (81 dims/zone)} & \multicolumn{2}{c}{OA (5 dims/zone)} \\
    \cmidrule(lr){3-4} \cmidrule(lr){5-6}
    Kernel & Metric & Global & Local & Global & Local \\
    \midrule
    \multirow{2}{*}{Squared-exp.}       & L1 & 0.4959 & 0.1437 & 0.0471 & \textbf{0.0266} \\
                                        & L2 & 0.4962 & 0.1606 & 0.0548 & \textbf{0.0347} \\
    \multirow{2}{*}{Mat\'ern}           & L1 & 0.4946 & 0.0902 & 0.0411 & \textbf{0.0267} \\
                                        & L2 & 0.4949 & 0.1032 & 0.0472 & \textbf{0.0348} \\
    \multirow{2}{*}{Rational Quadratic} & L1 & 0.1240 & 0.0404 & 0.0316 & \textbf{0.0257} \\
                                        & L2 & 0.1247 & 0.0499 & 0.0343 & \textbf{0.0330} \\
    \bottomrule
  \end{tabular}
\end{table}

These results support the hypothesis presented in the Introduction: the use of local, zone-specific reduced coordinates seems to isolate the independent sources of geometric variation induced by each zone's FFD, resulting in a lower-dimensional and more regular set of regression inputs than either a single global latent code or the original, high-dimensional FFD weights, and therefore leads to a KRR surrogate for the QoI with a lower leave-one-out error in almost all combinations of test case, kernel and error measure.

\subsection{Drag Distributions of Sampled and Decoded Geometries}
\label{sec:drag_dist}

\begin{figure}[t]
  \centering
  \includegraphics[width=0.9\textwidth]{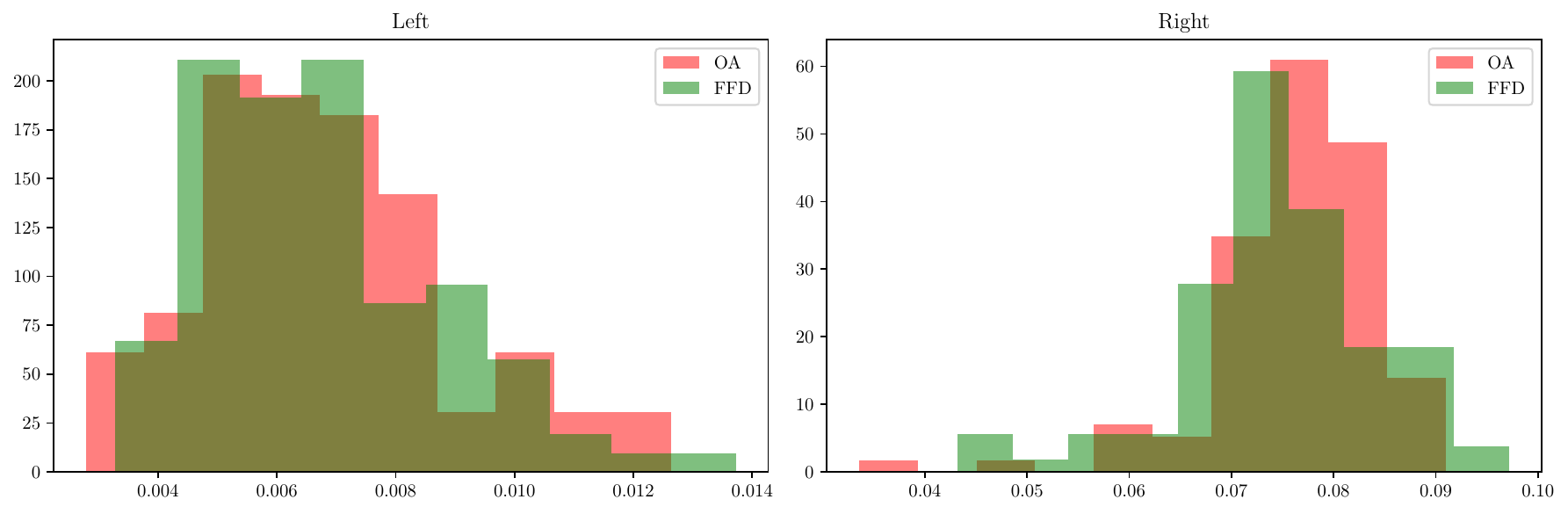}
\caption{Two-cylinder dam break (Section~\ref{sec:case_dambreak}): empirical distributions of the drag coefficient computed by the full-order solver on the left cylinder (left panel) and on the right cylinder (right panel), for $100$ out-of-sample FFD geometries (``FFD'') and for the same geometries after encoding and decoding through the trained autoencoder (``OA'').}  \label{fig:drags_dambreak}
\end{figure}

\begin{figure}[p]
  \centering
  \includegraphics[width=\textwidth]{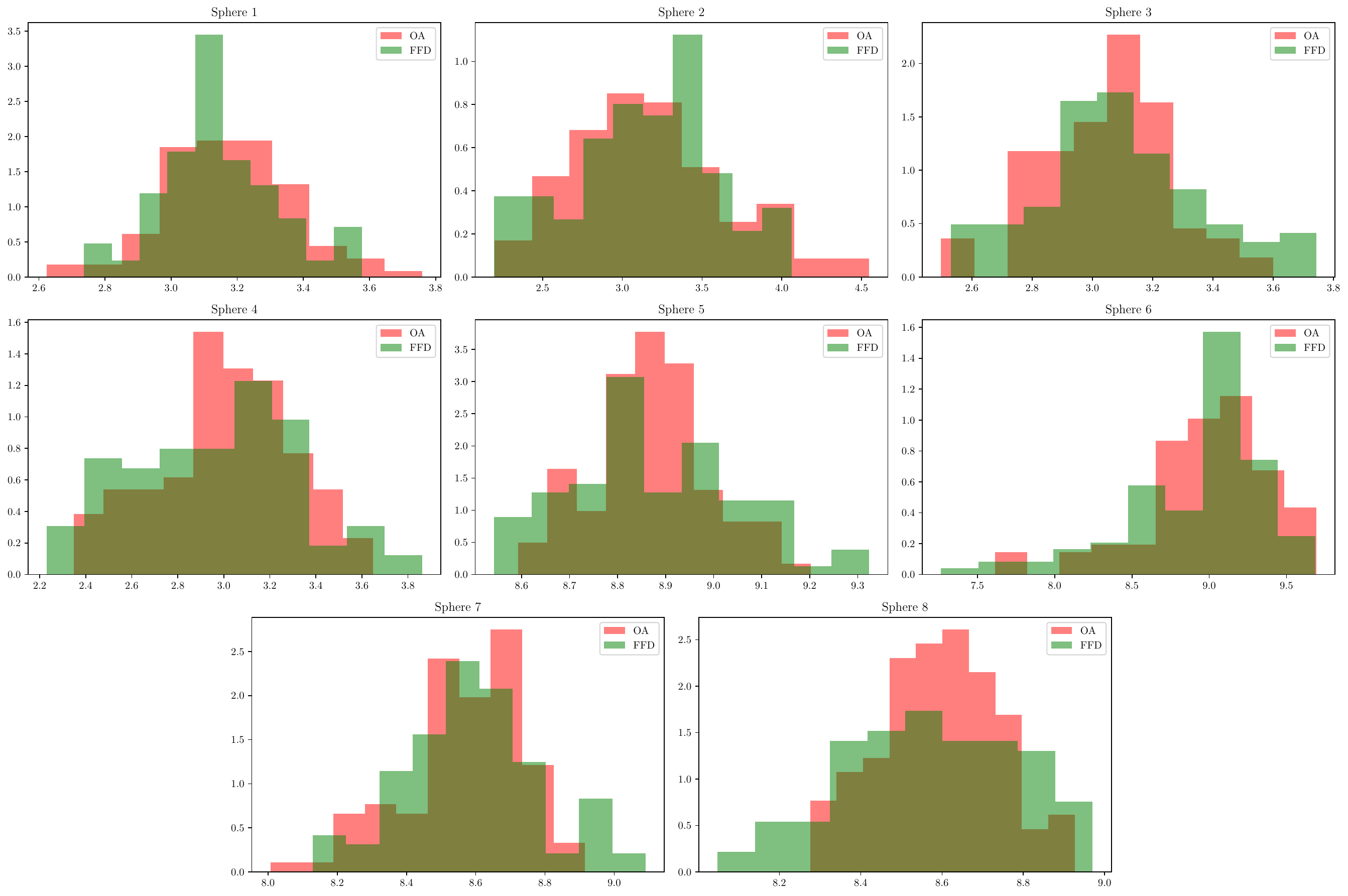}
\caption{Eight-sphere cube (Section~\ref{sec:case_spheres}): empirical distributions of the drag coefficient computed by the full-order solver on each of the eight spheres (one panel per sphere), for $100$ out-of-sample FFD geometries (``FFD'') and for the same geometries after encoding and decoding through the trained autoencoder (``OA'').}
\label{fig:drags_sphere}
\end{figure}

The leave-one-out comparison shown in Tables~\ref{tab:dambreak} and~\ref{tab:spheres} is, by definition, limited to the CFD-labelled samples. As an additional check, Figures~\ref{fig:drags_dambreak} and~\ref{fig:drags_sphere} show two empirical distributions of the drag coefficients calculated by the full-order solver. The first one (called ``FFD'') is derived from 100 new FFD samples that are not part of the 600-shape autoencoder training set, simulated directly on their original geometries. The second one (called ``OA'') is based on the same 100 samples, which are first encoded and then decoded using the trained zone-wise SOAEs, with the volume-preserving layer $A_k$ added to the decoder (Section~\ref{sec:oae}), before being simulated. Since both groups of geometries are exactly volume-consistent by construction, the differences between the two histograms cannot be due to any discrepancy in the enclosed volume; rather, they result from the autoencoder's reconstruction error, that is, the term $\mathcal{L}_{\mathrm{rec}}^{(k)}$ in Proposition~\ref{prop:w2}. In both test cases, the ``OA'' and ``FFD'' drag distributions closely match in shape and support, showing that the autoencoder accurately reconstructs unseen shapes. Hence, the drag distribution of the decoded, volume-corrected geometries closely matches that of the unreduced samples. This agrees with the small reconstruction error underlying the $W_2$ bound of Proposition~\ref{prop:w2}, although that bound refers to the geometry distribution; applying it to the QoI would also require assuming that the map from geometry to QoI is Lipschitz.

\section{Conclusion}
\label{sec:conclusion}

We have developed a zone-wise generative reduction approach for use with multi-zone meshes, in which each zone is deformed independently using its own volume-preserving Free-Form Deformation (FFD) map, compressed by a specific orthogonal autoencoder, and connected to the quantity of interest through a local Kernel Ridge Regression surrogate, rather than depending on a single global model. The method builds on four existing components (FFD, volume correction, SOAE, and KRR), with only a small change to the autoencoder initialisation; the innovation is integrating these components on a zone-by-zone basis. First, we used the symmetric orthogonal autoencoder described in \cite{brivio_deep_2025}, with a modified EYS initialisation (in which all the biases beyond the first layer are set to zero) and an invertible, bilipschitz hyperbolic activation function, the linear layers of which are directly initialised by means of iterated SVD reduction of the training snapshots. As a result, it achieves high-quality reconstruction without gradient-based training. Although the encode--decode map $\Phi_k$ is idempotent by design, this does not guarantee exact reconstruction of the true, volume-constrained data manifold, and the composite map $A_k\circ\Phi_k$ used in practice is not idempotent; therefore, the reconstruction error remains the appropriate measure of generative fidelity. Second, we recall a simple 2-Wasserstein bound that assumes no Gaussianity or other parametric conditions and measures the distributional difference between the true FFD-sampled shape distribution and the distribution obtained by decoding the corresponding reduced coordinates. This bound depends only on the autoencoder's mean-squared reconstruction error, and its practical relevance at the level of the quantity of interest is supported by the close agreement between the ``FFD'' and ``OA'' drag distributions in Section~\ref{sec:drag_dist}. Third, we applied to zone-wise FFD the exact, closed-form, volume-preserving correction adapted from \cite{padula_generative_2024}, formulating it as a discrete divergence theorem applied to the boundaries of coherently oriented polytopes in $\mathbb{R}^k$---the type of mesh representation naturally used by finite-volume solvers such as OpenFOAM, and one that does not require the faces or cells to be triangulated. We implement this correction as a sweep of per-direction minimum-norm updates that reaches the required volume to machine precision in at most $k$ passes. In the examples considered, the same procedure, without case-specific modifications, reduces to preserving the cross-sectional area for the extruded ($k=2$) obstacles and to full volume preservation for the general polyhedral ($k=3$) inclusions. As a result, every geometry generated by the FFD in this study exactly satisfies its associated volume constraint.

We assessed four types of surrogate model setups that were created by combining {local} with {global} regression and {reduced} with {non-reduced} input coordinates, using two OpenFOAM benchmark problems — a two-cylinder dam break and an eight-sphere cube — in each case involving a mesh that is naturally divided into independently deformable regions and a vector-valued quantity of interest defined on a per-zone basis. In both benchmark problems, with three different kernels and two error criteria, the local and reduced surrogate outperformed all other options in ten of the twelve kernel--metric combinations (in the remaining two, both L2 errors in the dam-break case, the global reduced surrogate was slightly better), achieving about a 1.4- to 2.3-fold improvement over the global and non-reduced baseline in the lower-dimensional dam-break case and about a 4- to 19-fold improvement in the higher-dimensional eight-sphere case. This result indicates that localisation and dimensionality reduction offer complementary, not redundant, advantages: dimensionality reduction by itself decreases the input dimensionality, but a global regressor still links together the coordinates from unrelated zones, while localisation alone, without reducing the original FFD weights, results in a relatively high-dimensional input that requires a large number of samples.

Several avenues remain. In this study, the zone decomposition is predetermined and is aligned with the geometric partition that is already contained in the mesh; if the decomposition were to be learned or adapted directly from the data, or if zones with truly coupled physics were to be considered (rather than the almost-independent obstacles examined in this work), the method could be extended to cases where a natural zonal structure is not clear. Our regression benchmarks also used standard kernels with their default hyperparameters and deliberately avoided evidence maximisation to evaluate the effect of the coordinate representation clearly; it would be a natural next step to incorporate the local reduced coordinates into a fully tuned GPR model and to make use of its predictive uncertainty (for example in an active-learning or Bayesian-optimisation loop over the pool of 600 sample geometries, only a portion of which were fed through the costly solver in this case). In all the experiments, the volume-preserving projector from Section~\ref{sec:volume} was connected to the decoder as layer $A_k$ (Section~\ref{sec:oae}), so that each decoded ("OA") geometry—just as each raw FFD sample—exactly corresponds to its target volume or area; it would be logical to train the autoencoder directly on this volume-constrained manifold (for example by back-propagating through $A_k$) rather than applying the projector only at inference time. Lastly, extending the zone-wise approach to time-dependent or time-parameterised quantities of interest and adopting a Wasserstein-regularised training objective explicitly guided by Proposition~\ref{prop:w2}, rather than simply using a mean-squared reconstruction loss, are both promising avenues for future research.

\section*{Acknowledgements}
The authors acknowledge the support provided by INdAM-GNCS and the European Union NextGenerationEU, in the framework of the iNEST- Interconnected Nord-Est Innovation Ecosystem (iNEST ECS00000043 - CUP G93C22000610007) consortium.

\section*{Data availability}
The datasets generated during and analysed during the current study are available from the corresponding author on reasonable request.

\section*{Declaration of competing interest}
The authors declare that they have no known competing financial interests or personal relationships that could have appeared to influence the work reported in this paper.

\bibliographystyle{unsrt}
\bibliography{references}

\end{document}